\documentclass[12pt,reqno]{amsart}

\usepackage{tikz}
\usetikzlibrary{positioning}

\makeatletter
\def\l@subsection{\@tocline{2}{0pt}{2pc}{6pc}{}}
\makeatother

\usepackage{comment}

\usepackage{amsmath}
\usepackage{amssymb}
\usepackage{mathtools}
\usepackage{amsmath}
\usepackage{amssymb}
\usepackage{latexsym}
\usepackage{amsopn}
\usepackage{amsthm}
\usepackage{url}
\usepackage{multicol}

\usepackage[
  paperwidth=192mm,
  paperheight=262mm,
  hmargin=13.7mm,
  vmargin=19mm,
  headsep=12pt,
  footskip=12pt
]{geometry}

\usepackage{graphicx}
\graphicspath{ {./images/}}

\usepackage{tikz}
\usetikzlibrary{positioning}

\usepackage{accents}

\def\underTilde#1{{\baselineskip=0pt\vtop{\hbox{$#1$}\hbox{$\sim$}}}{}}

\def\bSigma{\underTilde{\Sigma}}
\def\bPi{\underTilde{\Pi}}
\def\bDelta{\underTilde{\Delta}}

 \newtheorem{thm}{Theorem}
 \newtheorem{cor}[thm]{Corollary}
 \newtheorem{lem}[thm]{Lemma}

\newtheorem*{theorem1}{Theorem A}
\newtheorem*{cor1}{Corollary A}
\newtheorem*{theorem2}{Theorem B}
\newtheorem*{theorem3}{Theorem C}
\newtheorem*{theorem4}{Theorem D}

\newtheorem{prop}[thm]{Proposition}

\theoremstyle{definition}
\newtheorem{defn}[thm]{Definition}

\newtheorem{rem}[thm]{Remark}

\theoremstyle{remark}

 \numberwithin{equation}{section}

\makeatletter
\renewcommand\thepart{\Roman{part}}

\renewcommand\part[1]{%
  \cleardoublepage
  \refstepcounter{part}%
  \addcontentsline{toc}{part}{Part \thepart: #1}%
  \begin{center}
    \bfseries\Large Part \thepart\\[1ex]
    \bfseries #1
  \end{center}
  \vspace{2em}
}
\makeatother

\begin{document}


\title{Determinacy and Epistemic Game Theory}

\author{Stuart Zoble \\ December 18, 2026}

\thanks{{\em Acknowledgments.}  We thank Adam Brandenburger for many illuminating discussions about game theory over the years.}
\thanks{This paper reworks and develops material from the 2025 preprint \cite{Zoble}.}

\address{Department of Mathematics, Albert Nerken School of Engineering, The Cooper Union for the Advancement of Science and Art, New York City}
\email{szoble@gmail.com \\ stuart.zoble@cooper.edu}


\begin{abstract}   \sloppy We show that for a pair $\mathrm{E}$ of relations between strategies and beliefs, under determinacy hypotheses which depend on the complexity of $\mathrm{E}$, a strategy belongs to a mutually $\mathrm{E}$-justified rectangle if and only if it can be played at a state where $\mathrm{E}$ holds and is common belief.  As an application, we extend the fundamental theorem of epistemic game theory to games definable over $\mathrm{HC}$ under projective determinacy.  We show that a strategy in such a game is rationalizable if and only if it is consistent with rationality and common belief in rationality, and is iteratively belief undominated if and only if it is consistent with undominatedness and common belief in undominatedness.  Without determinacy hypotheses, we establish the first equivalence for games with Baire class one payoffs, and the second for games with continuous payoffs.  We give examples illustrating a jump in complexity at the level of Baire class two and semicontinuous payoffs, respectively.  Our analysis provides a descriptive set-theoretic explanation of the fundamental theorem in terms of normed induction and measurable uniformization.
\end{abstract}


\maketitle




\section{Introduction}

The fundamental theorem of epistemic game theory provides an epistemic characterization, in terms of belief models, of the strategies that survive certain procedures for iteratively eliminating irrational or unjustified strategies.  In the setting of finite games, a strategy survives the iterated elimination of strictly dominated strategies, or equivalently the iterated elimination of strategies that are not a best response to any belief, if and only if it can be played at a state at which all players are rational, all players believe that all players are rational, and so on.  This paper asks what role set-theoretic assumptions play in extending this theorem to its full generality. We show that there is a close connection between this question and two central themes in descriptive set theory, the complexity of inductively defined sets and the existence of measurable uniformizations. This connection leads naturally to a hierarchy of extensions of the fundamental theorem under determinacy hypotheses of varying strength.

We develop a theory of interactive epistemics for pairs $\mathrm{E} = (\mathrm{E}_{\mathrm{1}},\mathrm{E}_{\mathrm{2}})$ of relations 
$$\mathrm{E}_{\mathrm{1}} \subseteq X_1 \times \Delta(X_2) \qquad \mbox{ and } \qquad \mathrm{E}_{\mathrm{2}} \subseteq X_2 \times \Delta(X_1),$$ where $X_1,X_2$ are Polish spaces, and each $\Delta(X_i)$ is the Polish space of Borel probability measures on $X_i$, which we call relations between strategies and beliefs.  Intuitively, $(s,\mu) \in \mathrm{E}_{\mathrm{i}}$ means the belief $\mu$ about the other player justifies player $i's$ choice of $s$.
Associated to each such $\mathrm{E}$ are two strategy rectangles.  The first is the maximal $\mathrm{E}$-justified rectangle
$$\mathrm{J(E)} \subseteq X_1 \times X_2,$$ which can be obtained by transfinite iterated deletion of non-$\mathrm{E}$-justified strategies.  The second is the rectangle $$\mathrm{CB(E)} \subseteq  X_1 \times X_2$$ 
consisting of strategies consistent with $\mathrm{E}$ and common belief in $\mathrm{E}$, defined using the universal type structure built over $X_1,X_2$.  It is easy to prove that $\mathrm{CB(E)}$ is itself an $\mathrm{E}$-justified rectangle, and hence that 
$$\mathrm{CB(E)} \subseteq \mathrm{J(E)}.$$ 
The reverse inclusion, which we establish for various classes of $\mathrm{E}$ under determinacy assumptions, is a question of the existence of types, or hereditarily coherent hierarchies of beliefs.  

\begin{theorem1}  Assume Projective Determinacy.  Then 
$$\mathrm{CB(E)} =  \mathrm{J(E)}$$ for any pair $\mathrm{E}$ of projective relations on underlying Polish spaces.
\end{theorem1}

We apply this theory to games through the best response relation $\mathrm{BR(G)}$ and the belief undominated relation $\mathrm{BU(G)}$ of a game $G$, both of which are pairs of relations of this form.  For our purposes a (two player strategic-form) game is a pair $G = (\pi_1,\pi_2)$ where each $\pi_i$ is a universally measurable bounded map 
$$\pi_i:X_1 \times X_2 \rightarrow \mathbb{R}$$ which
we extend to $\Delta(X_1) \times \Delta(X_2)$
by taking expectations. Our analysis yields the following extension of the fundamental theorem of epistemic game theory.

\begin{cor1}  Assume Projective Determinacy.  For a strategy $s$ in a definable\footnote{By definable we mean that the graphs of the payoff functions are projective.  Equivalently, after identifying each strategy space with a $G_{\delta}$ subset of the Hilbert cube homeomorphically, or with the Baire space via a Borel isomorphism (we may assume the spaces are uncountable), the resulting payoffs are first-order definable over the structure $(\mathrm{HC},\in)$ from a real parameter (see \cite{miller} section 19).} game $\mathrm{G}$ with bounded payoffs and Polish strategy spaces:
\begin{enumerate}
    \item[(a)] $s$ is rationalizable if and only if $s$ is consistent with rationality and common belief in rationality, and 
    \item[(b)] $s$ is iteratively belief undominated if and only if $s$ is consistent with undominatedness and common belief in undominatedness.
\end{enumerate}
\end{cor1}
 
\noindent Equivalently, in our notation, $$ \mathrm{CB(BR(G))} = \mathrm{J(BR(G))} \qquad \mbox{ and } \qquad  \mathrm{CB(BU(G))} = \mathrm{J(BU(G))}$$ for definable games $G$.  This theorem is a direct application of Theorem A and thus does not involve game-theoretic input outside of the observation that $\mathrm{E} = \mathrm{BR(G)}$ and $\mathrm{E} = \mathrm{BU(G)}$ are definable if the game $\mathrm{G}$ is definable.  The following results do not require determinacy hypotheses.

\begin{theorem2}  The following are equivalent for a strategy $s$ in a game $G$ with continuous, bounded payoffs and Polish strategy spaces:
\begin{enumerate}
\item $s$ is iteratively undominated 
\item $s$ is iteratively belief undominated
\item $s$ is consistent with undominatedness and common belief in undominatedness
\item $s$ is played with positive probability in a dominance equilibrium.  
\end{enumerate}
\end{theorem2}

That is, $\mathrm{CB(BU(G))} = \mathrm{J(BU(G))} = \mathrm{IU(G)}$ for continuous games. The iteratively undominated strategies $\mathrm{IU(G)}$ do not fit into our framework (of relations between strategies and beliefs), and while we show that the equivalence with the more stringent notion of iterated belief dominance holds level by level for continuous games, we also show the equality of $\mathrm{IU(G)}$ and $\mathrm{J(BU(G))}$ can fail for semicontinuous games.

\begin{theorem3}  The following are equivalent for a strategy $s$ in a game $G$ with bounded Baire class one payoffs and $\sigma$-compact Polish strategy spaces:
\begin{enumerate}
\item $s$ is rationalizable
\item $s$ is consistent with rationality and common belief in rationality
\end{enumerate}
\end{theorem3}

This improves the result of Arieli \cite{arieli} who established the equivalence in the class of continuous games, and his theorem is also a direct consequence of our results in the interactive epistemics framework.  The key point is that $\mathrm{BR(G)}$ is Borel for Baire class one games on $\sigma$-compact Polish spaces (it is closed for continuous games on any Polish spaces), and we will show directly that $\mathrm{J(E)}$ is analytic if the relations $\mathrm{E}$ are analytic, from which it will follow that $\mathrm{CB(E)} = \mathrm{J(E)}$.
On the other hand, we show that $\mathrm{BR(G)}$ can be complete coanalytic for Baire class two games, so our methods use determinacy assumptions at this level.\footnote{We use $\bPi^1_3$ determinacy for the proof of Theorem 1 for Borel measurable games, that is, the case that the underlying relation $\mathrm{E}$ is $\bPi^1_1$.  The argument applies to $\mathrm{E} \in \bSigma^1_3$ as well, and shows $\mathrm{J(E)} \in \bSigma^1_3$.  Measurable uniformizations for $\bSigma^1_4$ are then used. After the fact we will conclude $\mathrm{J(E)} \in \bSigma^1_2$ as $\mathrm{CB(E)} \in \bSigma^1_2$.}  

The sets $\mathrm{J(E)}$ will be co-inductively defined, arising as complements of the least fixed points of a monotone expansion operators (in game-theoretic language, they consist of strategies that survive iterated deletion), and so the mathematical issue is determining their complexity relative to the availability of measurable uniformizations, which can be lifted through the hierarchy of beliefs by our Type Lift Lemma. It is a straightforward consequence of this lemma that Theorem A extends to all games under the Axiom of Real Determinacy $\mathsf{AD}_{\mathbf{R}}$, providing a maximal extension of the fundamental theorem and illustrating the method of proof in the absence of these complexity issues.

\begin{theorem4}  Assume $\mathsf{AD}_{\mathbf{R}}$.
Suppose $\mathrm{E}$ is a relation between strategies and beliefs on underlying Polish spaces.  Then 
$$\mathrm{J(E)} = \mathrm{CB(E)}.$$
In particular, $$\mathrm{J(BR(G))} = \mathrm{CB(BR(G))}, \qquad \mathrm{J(BU(G))} = \mathrm{CB(BU(G))}$$ for any game $\mathrm{G}$ with bounded payoffs and Polish strategy spaces.

\end{theorem4}
\begin{proof}  Under $\mathsf{AD}_{\mathbb{R}}$, every subset of every Polish space is universally measurable, and every relation on Polish spaces can be uniformized.  By definition $\mathrm{J(E)}$ is $\mathrm{E}$-justified, meaning $\mathrm{J}_{\mathrm{i}}\mathrm{(E)}$ is the projection on $X_i$ of the relation $$\{ (s,\mu) \ | \ s \in \mathrm{J}_{\mathrm{i}}\mathrm{(E)} \wedge (s,\mu) \in \mathrm{E}_{\mathrm{i}} \wedge \mu(\mathrm{J}_{\mathrm{j}}\mathrm{(E)}) = 1\}.$$
Here we have used the convention that when $i$ is used to index a player, $j$ will represent the other player. Letting $\mu^i$ be a uniformization of the relation above we conclude that each $\mu^i$ is total on $\mathrm{J}_{\mathrm{i}}\mathrm{(E)}$ and universally measurable.  By the Type Lift Lemma then there is $$t^i:\mathrm{J}_{\mathrm{i}}\mathrm{(E)}  \rightarrow T_i$$ such that for each $i$ and $s \in \mathrm{J}_{\mathrm{i}}\mathrm{(E)} $, $$\mbox{marg}_{X_j}(\lambda_i(t^i(s))) = \mu^i(s) \mbox { and } \lambda_i(t^i(s))(\mbox{graph}(t^j))= 1.$$  Here 
$T_i$ is the universal type space for player $i$ over $X_1,X_2$ and 
$$\lambda_i: T_i \rightarrow \Delta(X_j \times T_j)$$ is the type space homeomorphism in the sense of Brandenburger and Dekel \cite{brand}.  A straightforward induction for both players simultaneously establishes 
$$(s, t^i(s)) \in \mathrm{CB}^{\mathrm{n}}_{\mathrm{i}}\mathrm{(E)})$$ for $n \geq 1$ and $s \in \mathrm{J}_{\mathrm{i}}\mathrm{(E)}$.  Thus $\mathrm{J(E)} \subseteq \mathrm{CB(E)}.$  The reverse inclusion is immediate as $\mathrm{CB(E)}$ is an $\mathrm{E}$-justified rectangle.  The second part is immediate taking $\mathrm{E} = \mathrm{BR(G)}$ and $\mathrm{E} = \mathrm{BU(G)}$.  \end{proof} 

\subsection{Historical Remarks}  The fundamental theorem of epistemic game theory  
for compact and continuous games (in particular for finite games) provides an epistemic foundation in terms of belief models and common belief in rationality for two procedures (rationalizability and iterated dominance) for iteratively eliminating irrational or unjustified strategies from a game:\footnote{Note that $\mathrm{RCBR(G)} = \mathrm{CB(BR(G))}$ and $\mathrm{RAT(G)} = \mathrm{J(BR(G))}$ in our notation; for $\mathrm{IU(G)}$ see Definition 15.}
$$\mathrm{RCBR(G)} = \mathrm{RAT(G)} = \mathrm{IU(G)}.$$

This result has its origins in Tan and Werlang \cite{tw} and Brandenburger
and Dekel \cite{brand3} (see the comments by Perea in \cite{perea}, as well as the handbook article \cite{dekel}), but the statement doesn’t
seem to appear in the early literature in this form.
The notion of rationalizabililty is due to Pearce \cite{pearce} and Bernheim \cite{bern}.  In \cite{brand2}, {\em The Language of Game Theory}, Brandenburger writes:

\begin{quote}  "Given a game and an IU strategy for each player, we can build a belief model so that these strategies are consistent with RCBR in the model.  With this, we can say that the epistemic condition of RCBR not only implies that IU strategies will be played, but actually identifies this set (and no smaller set) of strategies. We get a characterization of the epistemic condition of RCBR.  This characterization result - which we call the Fundamental Theorem of EGT [epistemic game theory] - has been proved a number of times in a variety of different forms." 
\end{quote}

In the compact a continuous case, a convex separation argument shows that a strategy is a best response to a belief if and only if it is not strictly dominated by a mixed strategy\footnote{See Zimper \cite{zimper} for the convex separation argument and Theorem 19 below based on Pearce \cite{pearce} for a fixed point argument.}, and thus 
$\mathrm{RAT(G)} = \mathrm{IU(G)}$ for these games, but that commonly cited equivalence does not persist in larger classes of games.  We have therefore introduced the notion of belief dominance in order to have a companion epistemic characterization of dominance for our extensions, and show that iterated belief dominance and iterated strict dominance agree level by level for continuous games.

Much of the descriptive set theory underlying our analysis dates to the late 1960's and early 1970's and is due to Moschovakis.  Of particular importance are the First Periodicity Theorem (proved independently by Martin and Moschovakis), and the Second Periodicity Theorem and Normed Induction Theorem of Moschovakis, the latter based on what he calls \textit{Kleene's Amazing Second Recursion Theorem}  \cite[Theorem~10.2]{moschovakis2010}.

We have written this paper for a logic audience and it is self-contained as such.  Indeed, the basic objects of study are pairs of relations and pairs of maps on Polish spaces, as well as the Polish space of coherent hierarchies of beliefs (probability  measures), the basic theory of which is based on Brandenburger and Dekel \cite{brand} and carefully exposited in Appendix B.  

\section{Interactive Epistemics}  

\subsection{Basic Concepts}  Throughout $X_1$ and $X_2$ will be Polish spaces, and we identify Borel probability measures with their completions.  We adopt the convention that when $i$ is used to index a player, $j$ will represent the other player. 

We use the universal type structure from Brandenburger and Dekel \cite{brand}, consisting of Polish spaces $T_i$, called the universal type spaces, and homeomorphisms $$\lambda_i:T_i \rightarrow \Delta(X_j \times T_j).$$   A type $t$ is a coherent hierarchy of beliefs, and $\lambda_{i}(t)$ represents these beliefs as a single belief over the other player's strategy and type.  The details of the construction are given in Appendix B.

\begin{defn}[Relations between strategies and beliefs] We call a pair $\mathrm{E} = (\mathrm{E}_{\mathrm{1}}, \mathrm{E}_{\mathrm{2}})$ with each $$\mathrm{E}_{\mathrm{i}} \subseteq X_i \times \Delta(X_j)$$ a pair of relations between strategies and beliefs.  A product $$A_1 \times A_2 \subseteq X_1 \times X_2$$ is $\mathrm{E}$-justified if for every $i$ and $s \in A_i$ there is $\mu \in \Delta(X_j)$ such that $(s,\mu) \in \mathrm{E}_{\mathrm{i}}$ and $\mu(A_j) = 1$.  A pair of maps $$\mu^i:A_i \rightarrow \Delta(X_j)$$ is a self-supported measure assignment on $A_1 \times A_2$ if $\mu^i(s)(A_j) = 1$ for every $i$ and $s \in A_i$.  If in addition every such $(s,\mu^i(s)) \in \mathrm{E}_{\mathrm{i}}$, we call $(\mu^1,\mu^2)$ and $\mathrm{E}$-self-supported measure assignment. \end{defn}

\begin{defn}[The maximal justified rectangle]  We define $$\mathrm{J}_1(\mathrm{E}) = \bigcup \{ A_1 \ | \ \exists A_2 \ A_1 \times A_2 \mbox{ is } \mathrm{E}\mbox{-justified} \},$$
and similarly for player $2$.  We set $$\mathrm{J}\mathrm{(E)} = \mathrm{J}_{\mathrm{1}}\mathrm{(E)} \times \mathrm{J}_{\mathrm{2}}\mathrm{(E)} \subseteq X_1 \times X_2.$$  \end{defn}

\begin{lem} $\mathrm{J}\mathrm{(E)}$ is the maximal  $\mathrm{E}$-justified rectangle and is obtained by transfinite iterated deletion of non-$\mathrm{E}$-justified strategies.  \end{lem}

\begin{proof}  It is immediate that $\mathrm{J}\mathrm{(E)}$ is $\mathrm{E}$-justified and contains every $\mathrm{E}$-justified rectangle.  
We define $\mathrm{J}_i^{0}(\mathrm{E})  = X_i$ for each $i$, and $$\mathrm{J}_i^{\alpha+1}(\mathrm{E}) = \{ s \in \mathrm{J}_i^{\alpha}(\mathrm{E})  \ | \ \exists \mu \in \Delta(X_j) \ (s,\mu) \in \mathrm{E}_i \wedge \mu(\mathrm{J}_j^{\alpha}(\mathrm{E}) ) = 1\}, $$ taking intersections at limit ordinals.  This process stabilizes (no further eliminations for either player) in an $\mathrm{E}$-justified rectangle, by definition.  Conversely, an easy induction shows that the strategies belonging to either factor of $\mathrm{J}\mathrm{(E)}$ survive every elimination round.  Hence the iteration stabilizes at $\mathrm{J}\mathrm{(E)}$.  \end{proof}

\begin{defn}[Common Belief] We define 
$$\mathrm{CB}_i^1\mathrm{(E)} = \{ (s,t) \in X_i \times T_i \ | \ (s,\mbox{marg}_{X_j}(\lambda_i(t))) \in \mathrm{E}_{\mathrm{i}}   \},$$ and set 
$$\mathrm{CB}^{\mathrm{n+1}}_{\mathrm{i}}\mathrm{(E)} = \{ (s,t) \in \mathrm{CB}^{\mathrm{n}}_{\mathrm{i}}\mathrm{(E)} \ | \ \lambda_i(t)(\mathrm{CB}^{\mathrm{n}}_{\mathrm{j}}\mathrm{(E)}) = 1\}, $$ and $$\mathrm{CB}_{\mathrm{i}}\mathrm{(E)} = \mbox{proj}_{X_i}( \bigcap_{n > 0} \mathrm{CB}^{\mathrm{n}}_{\mathrm{i}}\mathrm{(E)}).$$  We set $$\mathrm{CB}\mathrm{(E)} =  \mathrm{CB}_{\mathrm{1}}\mathrm{(E)}\times \mathrm{CB}_{\mathrm{2}}\mathrm{(E)}$$ and refer to these as the strategies consistent with $\mathrm{E}$ and common belief in $\mathrm{E}$. \end{defn}

\begin{lem}  For a pair of relations $\mathrm{E}$ between strategies and beliefs $$\mathrm{CB(E)} \subseteq  \mathrm{J(E)}.$$
\end{lem}
\begin{proof}  Suppose $s \in \mathrm{CB}_{\mathrm{i}}\mathrm{(E)}$.  Then $$\mu (\mathrm{CB}_{\mathrm{j}}\mathrm{(E)}) = 1$$ and $(s,\mu) \in \mathrm{E}_{\mathrm{i}}$ where $\mu = \mbox{marg}_{X_j}(\lambda_i(t))$ for some $t$ with 
$$(s,t) \in  \bigcap_{n > 0} \mathrm{CB}^{\mathrm{n}}_{\mathrm{i}}\mathrm{(E)}. $$ 
To see this let $B \subseteq \bigcap_{n > 0} \mathrm{CB}^{\mathrm{n}}_{\mathrm{j}}\mathrm{(E)}$ be Borel so that $\lambda_i(t)(B) = 1$. Thus $\mbox{proj}_{X_j}(B) \subseteq \mathrm{CB}_{\mathrm{j}}\mathrm{(E)}$ is analytic and 
$\mu(\mbox{proj}_{X_j}(B)) = 1$ hence $\mu(\mathrm{CB}_{\mathrm{j}}\mathrm{(E)}) = 1.$
As $s$ was arbitrary we conclude that 
$\mathrm{CB(E)}$ is an $\mathrm{E}$-justified rectangle.  \end{proof}

\subsection{The Type Lift Lemma}  We are interested in the reverse inclusion in Lemma 5, and our type lift lemma shows that if $\mathrm{J}\mathrm{(E)}$ is universally measurable and carries a universally measurable $\mathrm{E}$-self supported measure assignment, then in fact $$\mathrm{CB}\mathrm{(E)} = \mathrm{J}\mathrm{(E)}.$$  We present the construction of $T_i$ and $\lambda_i$ in Appendix B.

\begin{lem} 
Let $X,Y$ be Polish spaces and let $f:X\to Y$ be universally
measurable. Then the pushforward map
\[
f_*:\Delta(X)\to\Delta(Y), \qquad \mu\mapsto f_*\mu,
\]
is universally measurable, and $$\mbox{graph}(f) \subseteq X \times Y$$ is universally measurable.
\end{lem}

\begin{proof}  These are standard consequences of  Bertsekas and Shreve, Propositions 7.44 and 7.46 and Corollary 7.46.1.  Fix $Q\in\Delta(\Delta(X))$, and define its barycenter
$\bar\mu\in\Delta(X)$ by
\[
\bar\mu(C)=\int_{\Delta(X)}\mu(C)\,dQ(\mu)
\]
for Borel $C\subseteq X$.  Let $B\subseteq Y$ be Borel. Since $f^{-1}(B)$ is universally
measurable, there are Borel sets $C,D\subseteq X$ such that
\[
C\subseteq f^{-1}(B)\subseteq D,
\qquad \bar\mu(D\setminus C)=0.
\]
Thus
\[
0=\int_{\Delta(X)}\mu(D\setminus C)\,dQ(\mu),
\]
so $\mu(D\setminus C)=0$ for $Q$-almost every $\mu$. Hence
\[
(f_*\mu)(B)=\mu(f^{-1}(B))=\mu(C)
\]
for $Q$-almost every $\mu$. Since $\mu\mapsto\mu(C)$ is Borel,
the map $\mu\mapsto(f_*\mu)(B)$ is measurable with respect to
the completion of $Q$.  The evaluation maps $\nu\mapsto\nu(B)$, for Borel $B\subseteq Y$,
generate the Borel $\sigma$-algebra on $\Delta(Y)$. Therefore
$f_*$ is measurable with respect to the completion of $Q$.
Since $Q$ was arbitrary, $f_*$ is universally measurable.  For the second assertion, the map from $(x,y)$ to $(f(x),y)$ is universally measurable and so $\mbox{graph}(f)$ is universally measurable as the inverse image of the closed diagonal in $Y \times Y$ under this map. \end{proof}

\begin{lem}[\textbf{Type Lift Lemma}]  Suppose $A_i \subseteq X_i$ is universally measurable for each $i$, and that the universally measurable maps $$\mu^i:A_i \rightarrow \Delta(X_j)$$ satisfy $\mu^i(s)(A_j) = 1$ for each $s \in A_i$ and each $i$.  Then there are universally measurable type assignments $$t^i:A_i \rightarrow T_i$$ such that for each $i$ and $s \in A_i$, $$\lambda_i(t^i(s)) = (\mbox{id}_{A_j},t^j)_\ast \mu^i(s),$$
equivalently,
$$\mbox{marg}_{X_j}(\lambda_i(t^i(s))) = \mu^i(s) \mbox { and } \lambda_i(t^i(s))(\mbox{graph}(t^j))= 1.$$  If in addition $\mathrm{E}_{\mathrm{i}}$ are relations between strategies and beliefs, and $(s,\mu^i(s)) \in \mathrm{E}_{\mathrm{i}}$ for every $i$ and $s \in A_i$, then each $$A_i \subseteq \mathrm{CB}_{\mathrm{i}}\mathrm{(E)}.$$
\end{lem}

\begin{proof} The lift argument involves the construction of the type spaces $T_i$ presented in Appendix B.  Recall that $X_i^0 = X_j$, and 
$$X_i^{n+1} = X_i^{n} \times \Delta(X_j^{n}) = 
X_j \times \Delta(X_j^0) \times  \Delta(X_j^1) \times \dots \times   \Delta(X_j^n).$$ 
We set $t^i_1(s) = \mu^i(s)$ for each $i$ and 
inductively for $n \geq 1$ define $$t_{n+1}^i(s) = (\mbox{id}_{A_j},t_{1}^j,...,t_{n}^j)_\ast \mu^i(s) \in \Delta(X_i^n)$$
simultaneously for each $i$.  Each $t_{n}^i$ is a universally measurable function by induction, since pushing forward a universally measurable measure assignment by a universally measurable map is universally measurable by Lemma 6. A straightforward induction using Lemma B9 (see also Remark B11) shows that $$t^i(s) = (t_{1}^i(s),t_{2}^i(s), t_{3}^i(s),...)$$ satisfies common certainty of coherency.  This is immediate for $n=1$.  Assuming for both players $$(t_1^j(s),...,t^j_n(s)) \in H_j^n$$ for every $s \in A_j$, we have $$t^i_{n+1}(s)(X_j \times H_j^{n}) = 1$$ for every $s \in A_i$, and $$\mbox{marg}_{X_i^{n-1}}(t^i_{n+1}(s)) = t^i_{n}(s)$$ holds by definition.  Thus $$t^i(s) = (t_{1}^i(s),t_{2}^i(s), t_{3}^i(s),...) \in T_i.$$ 
Moreover, each $t^i$ is universally measurable as each of its coordinate maps is universally measurable.

By uniqueness of the Kolmogorov extension $$\lambda_i(t^i(s)) =(\mbox{id}_{A_j},t^j)_*\mu^i(s)$$ as they have the same finite dimensional marginals. To see this, let $\nu_s = (\mbox{id}_{A_j},t^j)_*\mu^i(s)$, and let $$p_n^j: X_j \times T_j \rightarrow X_j \times \Delta(X_j^0) \times \Delta(X_j^1) \times ... \times \Delta(X_j^{n-1}) = X_i^n$$ be the projection for $n \geq 1$.  Then 
$$(p_n^j)_\ast \nu_s =  (p_{n}^{j} \circ (\mbox{id}_{A_{j}},t^j))_* \mu^i(s) = (\mbox{id}_{A_{j}},t^{j}_{1},...,t^{j}_{n})_* \mu^i(s) = t^{i}_{n+1}(s).$$  On the other hand, by definition $$(p_n^j)_\ast \lambda_i(t^i(s)) = t^i_{n+1}(s).$$

For the second part, suppose that $(\mu^1,\mu^2)$ is an $\mathrm{E}$-self-supported measure assignment in the sense of Definition 1.  We have 
$$(s,\mbox{marg}(\lambda_i(t^i(s))) = (s,t^i_1(s)) =  (s,\mu^i(s)) \in \mathrm{E}_{\mathrm{i}}$$
for each $s \in A_i$ and each $i$ so that each $$\mbox{graph}(t^i) \subseteq \mathrm{CB}^\mathrm{1}_{\mathrm{i}}\mathrm{(E)}.$$
It follows by induction that $$\mbox{graph}(t^i) \subseteq \mathrm{CB}^n_{\mathrm{i}}\mathrm{(E)}$$ for each $i$ and $n \geq 1$ hence each $A_i = \mbox{dom}(t^i) \subseteq \mathrm{CB}_{\mathrm{i}}\mathrm{(E)}$.  \end{proof}

\begin{cor} If $\mathrm{J(E)}$ is universally measurable and admits a universally measurable $\mathrm{E}$-self-supported measure assignment then $$\mathrm{CB(E)} = \mathrm{J(E)}.$$ \end{cor}

\subsection{Interactive Epistemics Under Determinacy}
The Type Lift Lemma reduces our main problem to the determining the complexity of $\mathrm{J(E)}$ and finding a universally measurable $\mathrm{E}$-self-supported measure assignment on $\mathrm{J(E)}$.  
We will use the periodicity theorems for uniformization, a measurability lemma of Kechris, and a lemma concerning the complexity of the set of probability measures concentrating on a projective set.   Specifically for $n > 0$ and Polish spaces $X,Y$
we use the following consequences of $\bPi^1_{2n+1}$-determinacy: 

\begin{enumerate}
    \item[(a)] $\bPi^1_{2n+1}$ is a ranked class,
    \item[(b)] Every $\bSigma^1_{2n+2}$ set is universally measurable, and every $\bSigma^1_{2n+2}$ relation $A \subseteq X \times Y$ has a universally measurable uniformization, and 
    \item[(c)] for a relation $A \subseteq X \times Y$ with $A \in \bSigma^1_{2n+1}$, $$\{ (x,\mu) \in X \times \Delta(Y) \ | \ \mu(A_x) = 1 \} \in \bSigma^1_{2n+1}. $$
\end{enumerate}

\noindent The Jankov-von Neumann theorem (and the fact that $\bPi^1_{1}$ is a ranked class) will be sufficient for our purposes in the analytic case.
We will also use the Kleene Fixed Point Lemma from \cite{kechris}, which does not require determinacy, for the pointclass $\bPi^1_{2n+1}$:

\begin{enumerate}
    \item[(d)]  There is a $\bPi^1_{2n+1}$ set $U \subseteq 2^{\omega} \times X$ such that $\{U_p \ | \ p \in 2^{\omega} \}$ is the family of all $\bPi^1_{2n+1}$ subsets of $X$, and $U$ has the property that for any $\bPi^1_{2n+1}$ subset $P$ of $2^{\omega} \times X$ there is $p \in 2^{\omega}$ such that $U_p = P_p$.
\end{enumerate}

\noindent Granting the four facts above, which we present in full detail in Appendix A, we can now prove our main determinacy result.

\begin{thm} Suppose $\mathrm{E}$ is a pair of relations between strategies and beliefs on underlying Polish spaces.  Then  $$\mathrm{CB(E)} = \mathrm{J(E)}$$ in each of the following cases:
\begin{enumerate}
    \item $\mathrm{E} \in \bSigma^1_1$ 
    \item $\mathrm{E} \in \bPi^1_1$ and $\bPi^1_3$ determinacy holds
    \item $\mathrm{E}$ is projective and $\mathsf{PD}$ holds
    \item $\mathsf{AD}_{\mathbb{R}}$ holds
\end{enumerate}
\end{thm}

\begin{proof}  We established (4) in the introduction. We will actually show 

\begin{equation}
    \bPi^1_{2n+1}\mbox{-determinacy} \wedge \mathrm{E} \in \bSigma^1_{2n+1} \Longrightarrow \mathrm{CB(E)} = \mathrm{J(E)} \in  \bSigma^1_{2n+1} 
    \tag{9.1}
\end{equation}
for $n > 0$, and for the analytic case $n=0$, we do not require determinacy and show 

\begin{equation}
    \mathrm{E} \in \bSigma^1_1 \Longrightarrow   \mathrm{CB(E)} = \mathrm{J(E)} \in \bSigma^1_1 
    \tag{9.2}
\end{equation}

We first establish the complexity part of the conclusion.  In the analytic case, once we show 
$\mathrm{J(E)} \in \bSigma^1_1$ it follows that $$\{ (s,\mu) \ | \ s \in \mathrm{J}_{\mathrm{i}}\mathrm{(E)} \wedge (s,\mu) \in \mathrm{E}_{\mathrm{i}} \wedge \mu(\mathrm{J}_{\mathrm{j}}\mathrm{(E)}) = 1\} \in \bSigma^1_1$$ by Lemma A3 so we may apply the Jankov-von Neumann uniformization theorem (Lemma A1) to find $(\mu^1,\mu^2)$ satisfying the hypotheses of the Type Lift Lemma and conclude that $\mathrm{CB(E)} = \mathrm{J(E)}$.  Similarly, for (2) and (3), for $n > 0$, we will first establish $$\mathrm{J(E)} \in \bSigma^1_{2n+1}.$$  We can then use measurable uniformizations of $\bSigma^1_{2n+2}$ from scales (see Theorem A4) to produce the universally measurable $\mathrm{E}$-self supported measure assignment required by the Type Lift Lemma.  That is 
$$\{ (s,\mu) \ | \ s \in \mathrm{J}_{\mathrm{i}}\mathrm{(E)} \wedge (s,\mu) \in \mathrm{E}_{\mathrm{i}} \wedge \mu(\mathrm{J}_{\mathrm{j}}\mathrm{(E)}) = 1\} \in \bSigma^1_{2n+1} \subseteq \bSigma^1_{2n+2}$$ by Lemma A8 and so we get universally measurable uniformizations $(\mu^1,\mu^2)$ by Theorem A6 and may apply Lemma 7 to conclude that $\mathrm{CB(E)} = \mathrm{J(E)}$.

Note that (2) follows from the $n=1$ assertion under $\bPi^1_3$-determinacy as $\mathrm{E} \in \bPi^1_1$ is a special case of (*) with $n =1$.  Note further that $\mathrm{CB(E)}$ is easily seen to be $\bSigma^1_{2}$ for $\mathrm{E} \in \bPi^1_1$ so $\mathrm{J(E)} \in \bSigma^1_{2}$ follows once the theorem is established.  

Thus the remaining issue is showing 
\begin{equation}
    \mathrm{E} \in \bSigma^1_{2n+1} \wedge \bPi^1_{2n+1} \mbox{ is a ranked class} \Longrightarrow \mathrm{J(E)} \in \bSigma^1_{2n+1}
    \tag{9.3}
\end{equation}
for any $n \geq 0$, with determinacy needed only for $n>0$ so that $\bPi^1_{2n+1} \mbox{ is a ranked class}$ (by First Periodicity; $\bPi^1_{1}$ is a ranked class in $\mathsf{ZFC}$; see Lemma A11).

Our argument here is based on the Normed Induction Theorem of Moschovakis \cite{moschovakis1974}
(see also \cite[Theorem~10.2]{moschovakis2010},
\cite[Exercise~35.29]{kechris} and \cite[7C.8]{mosch}), which we have stated as Lemma A11.
Since normed induction is central to our analysis, we will incorporate a proof of the instance required here, following the argument outlined in the hint to Exercise 35.29 of Kechris \cite{kechris}.

Let $\Gamma = \bPi^1_{2n+1}$ and $\breve{\Gamma} = 
\bSigma^1_{2n+1}$.  Thus we are assuming that $\Gamma$ is a ranked class.  As required by A11 (and in the proof we give here), we must verify that the expansion operator associated with iterated deletion is $\Gamma$ on $\Gamma$. This uses Lemma A8 which was also used above to establish that the relations to be uniformized belong to $\check{\Gamma}$.

Let $X=X_1\oplus X_2$ be the topological disjoint
union of the two strategy spaces (each space $X_i$ is clopen in $X$), and define
$\Psi:\mathcal{P}(X)\rightarrow\mathcal{P}(X)$ by

\begin{equation}
\Psi(A)=A\cup
\bigcup_{i=1,2}
\left\{
x\in X_i\ \middle| \
\neg \ \exists\mu\in\Delta(X_j)\
\bigl((x,\mu)\in\mathrm{E}_i
\wedge\mu(X_j\setminus A)=1\bigr)
\right\}.\ 
\tag{9.4}
\end{equation}

Thus if $A$ are the strategies already eliminated, then $\Psi(A)$ is the set of strategies eliminated after one further round.  It follows by induction that 
$$\Psi^{\alpha}(\emptyset) = X \setminus \mathrm{J}_{\mathrm{1}}^{\alpha}\mathrm{(E)} \oplus \mathrm{J}_{\mathrm{2}}^{\alpha}\mathrm{(E)},$$ where the iteration of $\Psi$ takes unions at limit stages.  
In particular, 

\begin{equation}
\Psi^{\infty}(\emptyset) = X \setminus \mathrm{J}_{\mathrm{1}}\mathrm{(E)} \oplus \mathrm{J}_{\mathrm{2}}\mathrm{(E)}
    \tag{9.5}
\end{equation}

The operator $\Psi$ is expansive and monotone.
Indeed, $A\subseteq\Psi(A)$ by definition, and if $A\subseteq B$,
then any measure concentrating on $X_j\setminus B$ also
concentrates on $X_j \setminus A$, so
$\Psi(A)\subseteq\Psi(B)$. Thus $\Psi$ is an expansion
in the terminology of Exercise 35.29 of \cite{kechris}.
We claim that $\Psi$ is $\Gamma$ on $\Gamma$, that is, if $Y$ is Polish and $A\in\Gamma(Y\times X)$, then $$A_\Psi=\{(y,x)\in Y\times X \ | \ x\in\Psi(A_y)\}$$
is also in $\Gamma$.  

For $A\in\Gamma(Y\times X)$, let
$B_j=(Y\times X_j)\setminus A$.  Since $B_j \in \breve{\Gamma}$ we have
$$\hat B_j=
\{(y,\mu)\in Y\times\Delta(X_j)
\ | \  \mu((B_j)_y)=1 \} \in\breve{\Gamma}$$ by Lemma A8 (and Lemma A3 for the analytic case).
Since $\mathrm{E}_i \in \check\Gamma$ by assumption, the relation
$$\{(y,x)\in Y\times X_i \ | \ 
\exists\mu \in \Delta(X_j) \ 
((x,\mu)\in\mathrm{E}_i \wedge(y,\mu)\in\hat B_j)\}$$
belongs to $\breve{\Gamma}$ by closure under finite intersections and projections.  Taking relative complements and finite unions gives $A_\Psi\in\Gamma$.  

At this point we could apply Lemma A11, and indeed, what follows can be adapted into a proof of Lemma 11. Let $U\subseteq2^\omega\times X$ be
$2^\omega$-universal for $\Gamma(X)$, chosen to have
the fixed-point property of Lemma A13.
Let $\psi:U\rightarrow\mathrm{ORD}$ be a $\Gamma$-rank.
We use the extended comparison relation $<^*_\psi$
from 34.2 of \cite{kechris}, so
$$
u<^*_\psi v
\quad\Longleftrightarrow\quad
u\in U\wedge
\bigl(v\notin U\vee
(v\in U\wedge\psi(u)<\psi(v))\bigr).
$$
This relation belongs to $\Gamma$.  Define
$$
P=
\left\{(q,x)\in2^\omega\times X \ \middle|\
x\in\Psi\bigl(\{z\in X \ | \
(q,z)<^*_\psi(q,x)\}\bigr)
\right\}.
$$
To see that $P\in\Gamma$, let
$$
A=
\{(q,x,z)\in2^\omega\times X\times X \ | \
(q,z)<^*_\psi(q,x)\}.
$$
Then $A\in\Gamma$, and since $\Psi$ is $\Gamma$ on
$\Gamma$, so is
$$
A_\Psi=
\left\{(q,x,y) \ \middle|\
y\in\Psi\bigl(\{z \ | \
(q,z)<^*_\psi(q,x)\}\bigr)
\right\}.
$$
Thus
$$P=\{(q,x) \ | \ (q,x,x)\in A_\Psi\}\in\Gamma.$$
By the fixed-point property of $U$, there is
$p_0\in2^\omega$ with
$$P_{p_0}=U_{p_0}.$$

\noindent Let $S=P_{p_0}=U_{p_0}$ and for $x\in X$, let
$$D_x=\{z\in X \ | \ (p_0,z)<^*_\psi(p_0,x)\}.$$
Then
\begin{equation}
x\in S\quad\Longleftrightarrow\quad x\in\Psi(D_x) \quad\Longleftrightarrow\quad . x\in\Psi(\{z\in X \ | \ (p_0,z)<^*_\psi(p_0,x)\})
\tag{9.6}
\end{equation}
We claim that
\begin{equation}
    S=\Psi^\infty(\emptyset).
    \tag{9.7}
\end{equation}

Here the iteration starts at $\emptyset$, applies $\Psi$ at successor stages, and takes unions at limit stages.  Regarding the defining equation (9.6) for the fixed point,
write $S=S_1\oplus S_2$ and let $\varphi$ be the norm on
$S$ induced by $\psi$, extended by $\infty$ outside $S$,
that is,
\[
\varphi(s)=
\begin{cases}
\psi(p_0,s) & \text{if } s\in S,\\
\infty & \text{otherwise}.
\end{cases}
\]
Thus, for all $s,t\in X$,
\[
(p_0,t) <_\psi^*(p_0,s)
\quad\Longleftrightarrow\quad
\varphi(t)<\varphi(s).
\]
The defining equation (9.6) therefore becomes
\[
s\in S_i\quad\Longleftrightarrow\quad
\forall\mu\in\Delta(X_j)\quad
(s,\mu)\in E_i
\implies
\mu\bigl(\{t\in S_j \mid
\varphi(t)<\varphi(s)\}\bigr)>0.
\]
That is, a strategy belongs to $S_i$ if and only if every belief justifying
that strategy assigns positive probability to strategies of the
other player of strictly lower rank.  We can now sketch the two directions of (9.7).  For strategies in $S_i$, every justifying belief assigns positive probability to strategies of strictly lower rank. By induction on rank, these have already been eliminated by stage $\varphi(s)$ so that $s$ itself is eliminated at stage 
$\varphi(s)+1$.  For strategies outside $S_i$, since their rank is $\infty$, there exists a justifying belief assigning probability one to $X_j\setminus S_j$, and so
\[
(X_1\setminus S_1)\times(X_2\setminus S_2)
\]
is an $E$-justified rectangle.  We now give the formal details of the proof of (9.7).  

We show first for $x\in S$, by induction on $\gamma=\psi(p_0,x)$, that
$$x\in\Psi^{\gamma+1}(\emptyset).$$
Every $z\in D_x$ belongs to $S$ and has rank strictly
less than $\gamma$. By the induction hypothesis,
$$D_x\subseteq\Psi^\gamma(\emptyset).$$
Since $x\in\Psi(D_x)$, monotonicity gives
$$
x\in\Psi(D_x)\subseteq\Psi^{\gamma+1}(\emptyset).
$$
Thus we have established $S\subseteq\Psi^\infty(\emptyset)$.

Conversely, if $x\notin S$, then $(p_0,x)\notin U$,
so $D_x=S$. The equivalence defining $S$ therefore
gives $x\notin\Psi(S)$. Hence $\Psi(S)\subseteq S$, and therefore $\Psi(S)=S$ as $\Psi$ is expansive.   By monotonicity, an induction on $\beta$ now gives
$$\Psi^\beta(\emptyset)\subseteq S$$
for every $\beta$, which proves the claim.

Recalling the definition of $\Psi$ we conclude 
that $$X \setminus (\mathrm{J}_{\mathrm{1}}\mathrm{(E)} \oplus \mathrm{J}_{\mathrm{2}}\mathrm{(E)}) = \Psi^{\infty}(\emptyset) = S \in \Gamma.$$  Since each $X_i$ is clopen in $X$ we get $\mathrm{J}_{\mathrm{i}}\mathrm{(E)} \in \breve{\Gamma}$ as desired.  \end{proof}

\subsection{$\mathrm{E}$-Equilibrium and the Compact Case}  The fundamental theorem of epistemic game theory in the compact case can be proved without the type lift lemma (see \cite{Zoble}) but we will use such a lift here.

\begin{defn}  A pair $(\mu_1,\mu_2)$ is an $\mathrm{E}$-equilibrium if $$\mu_i\{ s \in X_i \ | \ (s,\mu_j) \in \mathrm{E}_{\mathrm{i}} \}) = 1$$ for each $i$. \end{defn}

\begin{lem}  Suppose $\mathrm{E}$ is a relation between strategies and beliefs and $(\mu_1,\mu_2)$ is an $\mathrm{E}$-equilibrium.  Then for each player $i$
    $$\mu_i( \mathrm{CB}_{\mathrm{i}}\mathrm{(E)} ) = 1.$$
\end{lem}
\begin{proof}  There must be Borel sets 

$$B_i \subseteq \{ s \in X_i \ | \ (s,\mu_j) \in \mathrm{E}_{\mathrm{i}} \}$$
such that $\mu_i(B_i) = 1$ for each $i$.  Thus $$\mu^i(s) = \mu_j$$ defines an $\mathrm{E}$-self-supported measure assignment on $B_1 \times B_2$ and the Type Lift Lemma applies.  In this case (constant measure assignment) it is instructive to construct the types explicitly.  We define types $(t^1,t^2)$ inductively that will satisfy 
$$
\lambda_i(t^i)=\mu_j\otimes\delta_{t^j}.
$$
Granting this, simultaneous induction for both players shows $$B_i \times \{t^i\} \subset \mathrm{CB}_\mathrm{i}^\mathrm{n}\mathrm{(E)}$$ for $n \geq 1$.  To construct each  
 $$t^i = (t^i_1,t^i_2,....) \in T_i$$ we set $t_1^i = \mu_j$.  For the induction step, we define 
$$t^i_{n+1} = t^i_n \otimes \delta_{\{t^j_n\}}.$$
Thus $$t^i_{n+1} = \mu_j \otimes \delta_{t^j_1} \otimes ... \otimes \delta_{t^j_n}$$ and hence $$\mbox{marg}_{X_i^{n-1}}( t^i_{n+1}) =  t^i_{n} $$ where $X_i^{n}$ is the $n^{th}$ space of uncertainty for player $i$. It is easily checked that each $t_n^i$ is hereditarily coherent so each $t^i \in T_i$.  Since $\lambda_i(t^i)$ and $\mu_j \otimes \delta_{t^j}$ have the same finite dimensional marginals there are equal. 
\end{proof}

\begin{thm}[Compact Case]  Suppose each $X_i$ is compact and each $$\mathrm{E}_{\mathrm{i}} \subseteq X_i \times \Delta(X_j)$$ is closed.  Then $$\mathrm{CB(E)} = \mathrm{J(E)}.$$  If each $\mathrm{E}_{\mathrm{i}}$ has full belief projection 
$$\mbox{proj}_{\Delta(X_j)}(\mathrm{E}_{\mathrm{i}}) = \Delta(X_j)$$then there is an $\mathrm{E}$-equilibrium. \end{thm}

\begin{proof} For the first part we note that $\mathrm{J(E)}$ is closed.  To see this assume $s_n \in \mathrm{J}_{\mathrm{i}}\mathrm{(E)}$,
as witnesses by $\mu_n$, and that $s_n$ converges to some $s \in X_i$.  Passing to a subsequence we can assume that $\mu_n$ converges to some $\mu \in \Delta(X_j)$ and so conclude that $\mu$ concentrates on the closure of $\mathrm{J}_{\mathrm{j}}\mathrm{(E)}.$  This shows that the closure of $\mathrm{J(E)}$ is $\mathrm{E}$-justified, so $\mathrm{J(E)}$ is closed by maximality.

We can find a Borel uniformization of the set 
$$\{ (s,\mu) \ | \ s \in \mathrm{J}_{\mathrm{i}}\mathrm{(E)} \wedge (s,\mu) \in \mathrm{E}_{\mathrm{i}} \wedge \mu(\mathrm{J}_{\mathrm{j}}\mathrm{(E)}) = 1\},$$ as each fiber is compact, and then apply the Type Lift Lemma.  For the second part, let $\mathrm{E}_i(\nu)=\{s_i \ | \ (s_i,\nu) \in \mathrm{E}_i\}$.  Define
\[
F(\mu_1,\mu_2)
=\Delta\bigl(E_1(\mu_2)\bigr)\times \Delta\bigl(E_2(\mu_1)\bigr).
\]
on the compact and convex space $\Delta(X_1)\times \Delta(X_2)$.  Full belief projection gives nonempty, convex values.  To see that $F$ has closed graph, observe that
\[
\eta_i\in\Delta(E_i(\mu_j))
\quad\Longleftrightarrow\quad
(\eta_i\otimes\delta_{\mu_j})(E_i)=1.
\]
The product measure depends continuously on $(\eta_i,\mu_j)$ in the weak
topology, and concentration on the closed set $E_i$ is preserved under
weak limits. The Fan--Glicksberg theorem (see \cite{glicksberg}
gives a fixed point of $F$, which is precisely an $E$-equilibrium.  \end{proof}

\section{The Best Response and Belief Undominated Relations of a Game}
Throughout $X_1$ and $X_2$ will be Polish spaces, and 
$$\lambda_i:T_i \rightarrow \Delta(X_j \times T_j)$$  will denote the type map where $T_i$ is the universal type space for $i$ built over $X_1,X_2$.  Here and elsewhere we adopt the convention that when $i$ is used to index a player, $j$ will represent the other player.  We consider two-player strategic-form games of the form $G = (\pi_1,\pi_2)$ where each $\pi_i$ is a universally measurable bounded map 
$$\pi_i:X_1 \times X_2 \rightarrow \mathbb{R}$$ which we extend to $\Delta(X_1) \times \Delta(X_2)$ by taking expectations, where $\Delta(X_i)$ is the Polish space of Borel probability measures on $X_i$.  That is, we extend to a bounded and universally measurable (see \cite{shreve} Proposition 7.46) map 
$$\pi_i: \Delta(X_1) \times \Delta(X_2) \rightarrow \mathbb{R}$$
defined by $$\pi_i(\mu,\nu) = \int_{X_1 \times X_2} \pi_i(s,t) d (\mu \otimes \nu)(s,t).$$

In what follows, we identify Borel probability measures with their completions.

\begin{defn}[Belief Undominated and Best Response relations] We naturally associate two relations between strategies and beliefs to a game $\mathrm{G}$, the best response relation $\mathrm{BR(G)}$ defined by $$\mathrm{BR}_{\mathrm{i}}\mathrm{(G)} = \{ (s, \mu) \ | \ \forall t \in X_i  \ \pi_i(s,\mu) \geq \pi_i(t,\mu) \} \subseteq  X_i \times \Delta(X_j) $$
and the belief undominated relation 
$\mathrm{BU(G)}$ defined by 
$$\mathrm{BU}_{\mathrm{i}}\mathrm{(G)} = \{ (s, \mu) \ | \ \forall \nu \in \Delta(X_i) \ \mu( \{t \ | \ \pi_i(s,t) \geq \pi_i(\nu,t) \}) > 0\} \subseteq X_i \times \Delta(X_j). $$  We set $\mathrm{BU}\mathrm{(G)} =\mathrm{BU}_{\mathrm{1}}\mathrm{(G)} \times \mathrm{BU}_{\mathrm{2}}\mathrm{(G)}$ and  $\mathrm{BR}\mathrm{(G)} = \mathrm{BR}_{\mathrm{1}}\mathrm{(G)} \times \mathrm{BR}_{\mathrm{2}}\mathrm{(G)}.$

\end{defn}

\begin{defn}[Iteratively Belief Undominated and Rationalizable Strategies] Strategies in either factor of $\mathrm{J(BU(G))}$ are called iteratively belief undominated, and those in the factors of $\mathrm{CB(BU(G))}$ are said to be consistent with undominatedness and common belief in undominatedness.
Strategies in $\mathrm{J(BR(G))}$ are customarily called rationalizable strategies, and strategies in $\mathrm{CB(BR(G))}$ are said to be consistent with rationality and common belief in rationality, or $\mathrm{RCBR}$ strategies.  Alternate notation is $\mathrm{RAT(G)} = \mathrm{J(BR(G))}$ and $\mathrm{RCBR(G)} = \mathrm{CB(BR(G))}$.  \end{defn}
 
\begin{defn}[Iteratively Undominated Strategies]  The similarly well-studied iteratively undominated strategies $$\mathrm{IU(G)} = \mathrm{IU}_{\mathrm{1}}\mathrm{(G)} \times \mathrm{IU}_{\mathrm{2}}\mathrm{(G)}$$ are obtained by iteratively deleting strictly dominated strategies with successor stages defined by  
$$\mathrm{IU}^{\alpha+1}_{\mathrm{i}}\mathrm{(G)} = \{ s \in \mathrm{IU}^{\alpha}_{\mathrm{i}}\mathrm{(G)} \ | \ \neg \ \exists \mu \in \Delta(X_i) \ \forall t \in \mathrm{IU}^{\alpha}_{\mathrm{j}}\mathrm{(G)} \ \pi_i(\mu,t) > \pi_i(s,t) \},$$ starting from $\mathrm{IU}^{0}_{\mathrm{i}}\mathrm{(G)} = X_i$, and taking intersections at limit stages.  This solution concept does not directly fit into the $\mathrm{E}$-justified framework.  It is immediate that $$\mathrm{J(BU(G))} \subseteq \mathrm{IU(G)}.$$ \end{defn}
 
 \begin{lem}  $\mathrm{IU(G)}$ is the maximum strategy rectangle $\text{U}_1 \times \text{U}_2$ with the undominated property, that is, for every $i$, $s \in U_i$ and $\mu \in \Delta(X_i)$ there is $t \in U_j$ such that $$\pi_i(s,t) \geq \pi_i(\mu,t).$$  The rectangle $\mathrm{J(BU(G))}$ is the maximum strategy rectangle $\text{U}_1 \times \text{U}_2$ with the belief undominated property, that is, for every for $i$ and $s \in U_i$, there is $\mu$ with 
$(s,\mu) \in \mathrm{BU}_\mathrm{i}\mathrm{(G)}$ and $\mu(U_j) = 1$.
The rectangle $\mathrm{J(BR(G))}$ is the maximum strategy rectangle $\text{U}_1 \times \text{U}_2$ with the best response property, that is, for every for $i$ and $s \in U_i$, there is $\mu$ with $(s,\mu) \in \mathrm{BR}_\mathrm{i}\mathrm{(G)}$ and $\mu(U_j) = 1$.  Consequently,  $$\mathrm{CB(BU(G))} \subseteq \mathrm{J(BU(G))} \subseteq \mathrm{IU(G)}.$$ \end{lem}

\begin{proof}  The rectangle $\text{IU}(G)$ has the undominated property, and any rectangle with the property survives the iteration.  The other two follow by Definition 2. For the last part, the first inclusion was established in Lemma 5, and the second inclusion follows as $\mathrm{J(BU(G))}$ clearly has the undominated property. \end{proof}

\begin{defn}  A pair $(\mu_1,\mu_2) \in \Delta(X_1) \times \Delta(X_2)$ is a dominance equilibrium of a game $G$ if 
$$\mu_i (\{ s \in X_i \ | \ (s,\mu_j) \in \mathrm{BU}_{\mathrm{i}}\mathrm{(G)}  \}) = 1$$ for each player $i$. \end{defn}

\begin{rem} This is an $\mathrm{E}$-equilibrium in the sense of Definition 10 with $\mathrm{E} = \mathrm{BU(G)}$. For the best response relation $\mathrm{BR(G)}$, the resulting notion is equivalent to Nash equilibrium.  In that case, note that Lemma 11 shows that a Nash equilibrium concentrates on strategies that are consistent with rationality and  
common belief in rationality. Similarly a dominance equilibrium concentrates on strategies consistent with undominatedness and common belief in undominatedness.
\end{rem}

\begin{thm} $\mathrm{CB(BR(G))} = \mathrm{J(BR(G))} = \mathrm{J(BU(G))} = \mathrm{IU(G)}$ for any compact and continuous game $\mathrm{G}$.
\end{thm}
\begin{proof}  We can give an extension of the Pearce proof \cite[Lemma~3]{pearce} to compact and continuous games using the notion of $\mathrm{E}$-equilibrium and Theorem 11.  Fix $s\in X_1$ and define $g:X_1\times X_2\to\mathbb R$ by
\[
g(r,t)=\pi_1(r,t)-\pi_1(s,t).
\]
Let
\[
E_1=\{(r,\mu)\mid g(r,\mu)=\max_{r'\in X_1}g(r',\mu)\}
\]
and
\[
E_2=\{(t,\sigma)\mid g(\sigma,t)=\min_{t'\in X_2}g(\sigma,t')\}.
\]
By compactness and continuity, both relations are closed and have
full measure projection. Hence there exists an $E$-equilibrium $(\sigma,\mu)$ by Theorem 11 where $E = (E_1,E_2)$. Consequently,
\[
\max_{r\in X_1}g(r,\mu)
=g(\sigma,\mu)
=\min_{t\in X_2}g(\sigma,t).
\]

Now suppose $s$ is undominated. Then
\[
\min_{t\in X_2}g(\sigma,t)\leq 0.
\]
It follows that
\[
\max_{r\in X_1}g(r,\mu)\leq 0,
\]
so that $s$ is a best response to $\mu$.  The converse is immediate.  It now follows easily (using the equivalence from the next theorem and both parts of Theorem 11) that
$$\mathrm{CB(BR(G))} = \mathrm{J(BR(G))} = \mathrm{J(BU(G))} = \mathrm{IU(G)}$$ for such a compact and continuous game.  This is the fundamental theorem of epistemic game theory referenced in the introduction.  \end{proof}

\begin{thm}  For any continuous game $G$ and strategy $s$ for player $i$, the following are equivalent:

\begin{enumerate}
\item $s$ is iteratively undominated 
\item $s$ is iteratively belief undominated
\item $s$ is consistent with undominatedness and common belief in undominatedness
\item $s$ is played with positive probability in a dominance equilibrium.  
\end{enumerate}
That is,
$$\mathrm{CB(BU(G))} = \mathrm{J(BU(G))} = \mathrm{IU(G)}.$$

\end{thm}
\begin{proof}  If $(\mu_1,\mu_2)$ is a dominance equilibrium with $\mu_i(\{s\}) > 0$ then there are Borel sets $B_i \subseteq X_i$ such that $s \in B_i$, each $\mu_i(B_i) = 1$, and for every $t \in B_i$ we have $(t,\mu_j) \in \mathrm{BU}_{\mathrm{i}}\mathrm{(G)}$.  It follows that $$B_1 \times B_2 \subseteq \mathrm{CB}_1(\mathrm{BU(G))} \times \mathrm{CB}_2(\mathrm{BU(G))}$$
by the Type Lift Lemma (see Lemma 7 and Lemma 11).

Lemma 17 establishes (3) implies (2), and (2) implies (1).

We now show (1) implies (4).  Suppose $s \in \mathrm{IU}_{\mathrm{i}}\mathrm{(G)}$.  Let $D_j \subseteq \mathrm{IU}_{\mathrm{j}}\mathrm{(G)}$ be countable and dense in $\mathrm{IU}_{\mathrm{j}}\mathrm{(G)}$ (and similarly define $D_i$).  The key point is there is a strategy $t_s \in \mathrm{IU}_{\mathrm{j}}\mathrm{(G)}$ such that 
$$\pi_i(s,t_s) = \pi_i(\mu,t_s)$$ whenever $\mu \in \Delta(X_i)$ satisfies $\pi_i(s,t) \leq \pi_i(\mu,t)$ for every $t \in \mathrm{IU}_j(G)$.  Otherwise, by continuity (as well as second countability of $X_j$) we would have a sequence $\nu_n$ of such measures with 
$$\mathrm{IU}_{\mathrm{j}}\mathrm{(G)} \subseteq \bigcup_{n<\omega} \{ t \in X_j \ | \ \pi_i(s,t) < \pi_i(\nu_n,t) \}$$
from which it follows that $s$ is strictly dominated on $\mathrm{IU}_{\mathrm{j}}\mathrm{(G)}$ by the measure $$\mu = \sum_{n<\omega} 2^{-(n+1)} \nu_n,$$ a contradiction.

From this it follows that $D_j \cup \{t_s\}$ contains all witnesses needed to certify $s \in \mathrm{IU}_{\mathrm{i}}\mathrm{(G)}$, that is, for every $\mu \in \Delta(X_i)$ there is $t \in D_j \cup \{t_s\}$ such that $$\pi_i(s,t) \geq \pi_i(\mu,t).$$
Indeed, either $\pi_i(s,t) > \pi_i(\mu,t)$ for some
$t \in \mathrm{IU}_{\mathrm{j}}\mathrm{(G)}$, in which
case the same holds for some $t \in D_j$ by continuity,
or we have $\pi_i(s,t_s) = \pi_i(\mu,t_s)$.

We now set  
$B_i^0 = \{s\} \cup D_i$ and $B_j^0 = D_j$.  By induction let $B_i^{n+1} = \{t_s \ | \ s \in B_j^n \} \cup B_i^n$ for each $i$, and set $$B_i = \bigcup_{n\geq 0} B_i^n$$ for each $i$.  Each set $B_i$ is countable, so there is a discrete measure $\mu_i$ concentrating on $B_i$ with $\mu_i(\{t\}) > 0$ for any $t \in B_i$.  Then $(\mu_1,\mu_2)$ is a dominance equilibrium with $\mu_i(\{s\}) > 0$ which establishes (4).\end{proof}

\begin{rem}  Note that the proof shows that undominated and belief undominated iterations agree level by level for continuous games.  This is because a strategy that is not strictly dominated against a surviving strategy set $Y$ for the other player has a belief $\mu$ concentrating on a countable subset of $Y$ that witnesses this.  \end{rem}

\begin{prop}  There is an upper semicontinuous game $\mathrm{G}$ with $$\mathrm{J(BU(G))} \subsetneq \mathrm{IU(G)}.$$

\end{prop}  
\begin{proof}  Let $X = \omega^{\omega}$ denote the Baire space.  We say $x \leq^* y$ if there is $N < \omega$ such that $x(n) \leq y(n)$ for all $n > N$.  It is a standard fact that if $\sigma \in \Delta(X)$ then there is $y \in X$ such that $$\sigma( \{ x \in X \ | \ x \leq^* y \}) = 1.$$  Let $p$ be a point not in  $X$ and define $\pi_1$ on $(X \sqcup \{p\}) \times X$ by $\pi_1(p,x) = 0$ and $\pi_1(y,x) = 1$ if $x \leq^* y$ and $0$ otherwise.  The payoff $\pi_2$ can be constant.  It follows that $$\mathrm{IU}_1(G) = X \sqcup \{p\}$$ yet there is no measure $\mu$ with $(p,\mu) \in \mathrm{BU}_\mathrm{1}\mathrm{(G)}$.  This can be turned into an upper semicontinuous example by redefining $\pi_1(y,x) = 2^{-N}$ where $N$ is least such that $x(n) \leq y(n)$ for every $n \geq N$, and $0$ if no such $N$ exists.  The sets 
$$\{ (x,y) \in \omega^{\omega} \times \omega^{\omega} \ | \ \pi_1(y,x) \geq a \}$$ are closed for any $a$.  The same argument now applies.  \end{proof}

\begin{thm}  Assume $\bPi^1_3$ determinacy holds.  For any Borel measurable game $G$, 
 $$\mathrm{CB(BU(G))} = \mathrm{J(BU(G))},$$
that is, for any strategy $s$ for player $i$ the following are equivalent:
\begin{enumerate}
\item $s$ is iteratively belief undominated
\item $s$ is consistent with belief undominatedness and common belief in belief undominatedness
\end{enumerate}    
\end{thm}
\begin{proof}  We show the relations $\text{BU}_\mathrm{i}\mathrm{(G)}$ are coanalytic for a game $G$ with Borel measurable payoffs so the result follows from Theorem 9.  Let $$D_i = \{ (s,\sigma,t) \in X_i \times \Delta(X_i) \times X_j \ | \ \pi_i(s,t) < \pi_i(\sigma,t) \}.$$  Note that the map $(\sigma,t) \to \pi_i(\sigma,t)$ is also Borel so $D_i$ is Borel and so is the map $$(s,\sigma,\mu) \to \mu((D_i)_{s,\sigma}).$$  Thus 
$(s,\mu) \notin \text{BU}_\mathrm{i}\mathrm{(G)}$ if and only if there is $\sigma \in \Delta(X_i)$ such that $\mu(D_{s,\sigma}) = 1$.  This shows that 
$\text{BU}_\mathrm{i}\mathrm{(G)}$ is the complement of the projection of a Borel set.  \end{proof}

\begin{rem}  We note that $\mathrm{BU(G)}$ can be $\bPi^1_1$-complete even for games with integer strategies.  Let $p$ be a point outside of $\omega^{<\omega}$, and let $X_1 = \omega^{<\omega} \cup \{p\}$ and $X_2 = \omega^{<\omega} \times \omega$.  For \(a\in X_1\), \(u\in \omega^{<\omega}\), and \(m\in\omega\), let $S(u)$ denote the immediate successors of $u$ and define the payoff for player $1$ by 
\[
\pi_1(a,(u,m))=
\begin{cases}
0
  & \text{if } a=p,\\
1
  & \text{if } m=2n \text{ and } a \in S(u) \\
-\tfrac12
  & \text{if } m=2n \text{ and } a=u,\\
2^{-n}
  & \text{if } m=2n,\ a\in \omega^{<\omega}\setminus (\{u\} \cup S(u)),
    \\
-1
  & \text{if } m=2n+1 \text{ and } a=u,\\
2^{-n}
  & \text{if } m=2n+1 \text{ and } a\in \omega^{<\omega}\setminus\{u\}.
\end{cases}
\]

Let $\pi_2$ be constant.  Fix a full-support measure $\nu \in \Delta(  \omega^{<\omega}\times\omega)$.
For each tree \(T\subseteq \omega^{<\omega}\), let
\[
A_T
  = \{(u,2n) \ | \ u\in \omega^{<\omega},\ n\in\omega\}
    \cup
    \{(u,2n+1) \ | \ u\in \omega^{<\omega}\setminus T,\ n\in\omega\}.
\]
Define \(\mu_T\in\Delta(X_2)\) by
\[
\mu_T(B)=\frac{\nu(B\cap A_T)}{\nu(A_T)}
\]
for a set $B\subseteq X_2$. The continuous reduction is \(T\mapsto(p,\mu_T)\).  

To see this, note that if $b$ is a branch of $T$ then $\mu$ defined by 
$\mu(\{b \upharpoonright k\}) =  2^{-k-1}$ strictly dominates $p$ almost surely.

Conversely, if a mixture $\sigma$ strictly
dominates $p$ $\mu_T$-almost surely, then 
then we may assume without loss of generality that
$\sigma(\{p\}) = 0$ (by conditioning on
$\omega^{<\omega}$), so letting $n$ go to infinity in the
even and odd payoff inequalities gives $\sigma[T] = 1$ and $\sigma(S(u)) \geq \tfrac12 \sigma(\{u\})$ for every $u$.
Some node has positive mass, and every such node has an immediate successor
of positive mass, yielding a branch of \(T\). Thus
$$T\text{ is well-founded}\quad\Longleftrightarrow\quad
(p,\mu_T)\in\mathrm{BU}_\mathrm{1}\mathrm{(G)}.$$

\end{rem}

\begin{lem}  Suppose $G$ is a game with bounded payoffs played on Polish strategy spaces. Then\footnote{An alternate proof of (2) under local compactness using $\omega$-models can be found in \cite[Theorem~7.9]{Zoble}.} 
\begin{enumerate}
    \item If the payoffs are continuous then $\mathrm{BR(G)}$ is closed 
    \item If the payoffs are Baire class one and the spaces are $\sigma$-compact then $\mathrm{BR(G)}$ is $G_{\delta}$
    \item If the payoffs are Borel then  $\mathrm{BR(G)} \in \bPi^1_1$.
\end{enumerate}
\end{lem}
\begin{proof} The best response relation $$\mathrm{BR}_\mathrm{1}\mathrm{(G)}= \{ (s,\mu) \in X_1 \times \Delta(X_2) \ | \ \forall t \in X_1 \ \pi_1(s,\mu) \geq \pi_1(t,\mu) \}$$ is coanalytic, since its complement is
\begin{equation}
\mbox{proj}_{X_1 \times \Delta(X_2)}
\{ (s,\mu,t) \in X_1 \times \Delta(X_2) \times X_1
\ | \ \pi_1(s,\mu) < \pi_1(t,\mu) \},
    \tag{26.1}
\end{equation}
and the inequality $\pi_1(s,\mu) < \pi_1(t,\mu)$ is Borel as $\pi_1$ is Borel.  This establishes (3).  
For (1) and (2) note that the extension of a continuous payoff $\pi_1$ to $X_1 \times \Delta(X_2)$ is continuous in the weak topology.  
It follows by bounded convergence that the extension $\pi_1(s,\mu)$ is Baire class one if $\pi_1$ is.
Thus the projection in (26.1) is open in the continuous case which establishes (1).  For (2), as $\pi_1(s,\mu)$ is Baire class one, the set being projected in (26.1) is an $F_{\sigma}$ (inverse image of an open set under a Baire class one map; see \cite[Definition~24.1 and Theorem~24.10]{kechris}).  Here we could cite the Arsenin-Kunugu Theorem \cite[Theorem~35.46(ii)]{kechris} to establish that the projection is Borel, but in 
this case the space $X_1$ is $\sigma$-compact and projecting along a compact space preserves closed sets, so the projection in (26.1) is $F_{\sigma}$ hence $\mathrm{BR}_\mathrm{1}\mathrm{(G)}$ is $G_{\delta}$.  \end{proof}

\begin{thm} \textnormal{(Arieli)}  For a continuous game $\mathrm{G}$ with Polish strategy spaces,
    $$\mathrm{CB(BR(G))} = \mathrm{J(BR(G))}.$$
\end{thm}
\begin{proof} By Theorem 9 (1) and Lemma 25 (1).
\end{proof}

\begin{thm}  For a Baire class one game $\mathrm{G}$ with $\sigma$-compact Polish strategy spaces, 
    $$\mathrm{CB(BR(G))} = \mathrm{J(BR(G))}.$$
\end{thm}
\begin{proof}  By Theorem 9 (1) and Lemma 25 (2).
\end{proof}

\begin{thm}  Assume $\bPi^1_3$-determinacy. For a Borel measurable game $\mathrm{G}$ with Polish strategy spaces,
    $$\mathrm{CB(BR(G))} = \mathrm{J(BR(G))}.$$
\end{thm}
\begin{proof}  By Theorem 9 (2) and Lemma 25 (3).
\end{proof}

\begin{rem}  Both lower and upper semicontinuous real-valued functions on Polish spaces are of Baire class one.  In general, a function $f:X \rightarrow \mathbb{R}$ on a Polish space $X$ is of Baire class one if and only if, for every nonempty closed set $F \subseteq X$, the restriction $f\upharpoonright F$ has a point of continuity relative to $F$ (see \cite{oxtoby} or \cite{kechris}.  Note that a Polish space is locally compact if and only if it is homeomorphic to an open subspace of a compact Polish space.  Thus Theorem 27 applies, for example, to games played on subsets of Euclidean spaces which are
both $F_\sigma$ and $G_\delta$, with bounded payoffs
that have at most countably many points of discontinuity.  \end{rem}

\begin{prop} There is a bounded Borel measurable function
$$\pi: \mathbb{R} \times \mathbb{R} \rightarrow \mathbb{R}$$
with best response relation
$$\mathrm{BR}(\pi) = \{ (s,\mu) \in \mathbb{R} \times \Delta(\mathbb{R}) \ | \ \forall t \in \mathbb{R} \ \pi(s,\mu) \geq \pi(t,\mu) \}$$
that is $\bPi^1_1$-complete and hence not Borel. Moreover, $\pi$ can be Baire class two.
\end{prop}

\begin{proof} If $\pi$ is a bounded Borel map 
then $\mathrm{BR}(\pi)$ is coanalytic as observed in Lemma 26.  We give an example showing that $\mathrm{BR}(\pi)$ can be complete coanalytic even when $\pi$ is Baire class two.

Let $\text{TR}$ be the Polish space of trees on $\omega$, regarded as a closed subspace of the Cantor space $2^{(\omega^{<\omega})}$. Let
$$C = \{ (x,T) \in \omega^{\omega} \times \text{TR} \ | \ x \in [T] \},$$
where $[T]$ is the set of infinite branches of $T$. The set $C$ is closed.  Choose a homeomorphism
$$\phi: \omega^{\omega} \rightarrow \mathbb{R} \setminus \mathbb{Q}$$
and a topological embedding
$$\psi: \text{TR} \rightarrow \mathbb{R}.$$
The latter exists since $\text{TR}$ is a closed subspace of a Cantor space. Write $K = \psi(\text{TR})$, which is compact and hence closed in $\mathbb{R}$. We can move $C$ to
$$C' = \{ (\phi(x),\psi(T)) \ | \ (x,T) \in C \}
\subseteq (\mathbb{R} \setminus \mathbb{Q}) \times K.$$
The set $C'$ is relatively closed in $(\mathbb{R} \setminus \mathbb{Q}) \times K$, so it is the intersection of a closed subset of $\mathbb{R}^2$ with a $G_{\delta}$ set and hence $C'$ is $G_{\delta}$ in $\mathbb{R}^2$.  Its characteristic function $\pi$
is therefore bounded and Baire class two.

To see that $\mathrm{BR}(\pi)$ is complete coanalytic, fix an $r \in \mathbb{Q}$ and define
$$g: \text{TR} \rightarrow \mathbb{R} \times \Delta(\mathbb{R})$$
by
$$g(T) = (r,\delta_{\psi(T)}),$$
where $\delta_{\psi(T)}$ is the measure concentrating on $\{ \psi(T) \}$. The map $g$ is continuous, and
$$g(T) \in \mathrm{BR}(\pi) \quad \Longleftrightarrow \quad T \in \text{WF}$$
where $\text{WF}$ is the set of well-founded trees.  To see this, if $T$ is well-founded, then $\pi(s,\psi(T)) = 0$ for every $s \in \mathbb{R}$, so every strategy is a best response to $\delta_{\psi(T)}$. If $T$ is ill-founded, choose $x \in [T]$. Then
$$\pi(\phi(x),\delta_{\psi(T)}) = 1 > 0 = \pi(r,\delta_{\psi(T)}),$$
so $r$ is not a best response. Thus $g$ continuously reduces $\text{WF}$ to $\mathrm{BR}(\pi)$, 
showing that $\mathrm{BR}(\pi)$ is complete coanalytic and hence not Borel.  \end{proof}

\begin{thm} Assume $\mathrm{G}$ is a game with Polish strategy spaces and bounded payoffs, and that one of the following holds.

\begin{enumerate}
    \item $\bPi^1_3$ determinacy holds, and $\mathrm{G}$ is a Borel measurable game
    \item $\mathsf{PD}$ holds, and $\mathrm{G}$ is a definable game
    \item $\mathsf{AD}_{\mathbb{R}}$ holds.
\end{enumerate}
Then
$$\mathrm{CB(BU(G))} = \mathrm{J(BU(G))} \mbox{  and  } \mathrm{CB(BR(G))} = \mathrm{J(BR(G))} .$$
\end{thm}
\begin{proof}  This is immediate from Theorem 9 and the observation that $\mathrm{BU(G)}$ and $\mathrm{BR(G)}$ are coanalytic when $\mathrm{G}$ has Borel measurable payoffs.  When $\mathrm{G}$ has definable payoffs, $\mathrm{BU(G)}$ and $\mathrm{BR(G)}$ are definable as well. \end{proof}

\section{Concluding Remarks} Let us return to the fundamental theorem of epistemic game theory for finite games: 
$$\mathrm{RCBR(G)} = \mathrm{RAT{G}} = \mathrm{IU(G)},$$
or in our notation $$\mathrm{CB(BR(G))} = \mathrm{J(BR(G))} = \mathrm{J(BU(G))}.$$

\noindent A related notion is that of admissibility, or not being weakly dominated.  The strategies surviving the associated iterated deletion procedure are called iteratively admissible and denoted  $\mathrm{IA(G)}$. In our framework we can define the belief admissibility relation, $$\mathrm{BA}_{\mathrm{i}}\mathrm{(G)} \subseteq X_i \times \Delta(X_j)$$ 
by $(s,\mu) \in \mathrm{BA}_{\mathrm{i}}\mathrm{(G)}$ if there is no $\nu \in \Delta(X_i)$ such that $\pi_i(s,t) \leq \pi_i(\nu,t)$ for $\mu$-almost all $t \in X_j$ with $\pi_i(s,t) < \pi_i(\nu,t)$ on a set of positive $\mu$-measure.  Lemma 4 of \cite{pearce}, which can be proved by a convex separation argument, shows that in the context of finite games, a strategy is not weakly dominated if and only if it is a best response to a full-support measure.  As a consequence it is easy to see that $$\mathrm{J(BR(G))} =   \mathrm{J(BA(G))}$$ 
for finite games, that is, the iteratively belief admissible strategies are precisely the rationalizable strategies.   Thus we can rephrase the fundamental theorem for finite games using the three notions in our framework:  
$$\mathrm{CB(BR(G))} = \mathrm{J(BR(G))} = \mathrm{J(BU(G))} = \mathrm{J(BA(G))}.$$
\noindent Moreover elements of the argument of Theorem 20 show that $$\mathrm{CB(BA(G))} = \mathrm{J(BA(G))}$$ for continuous games, giving an epistemic characterization of iterated belief admissibility in terms of belief admissibility and common belief in belief admissibility.

We mention another application of $\mathsf{PD}$, by way of Theorem A4, which follows from the arguments of \cite{zoble2}.  For games with bounded projective payoffs, a common strategy prior is induced by a Nash equilibrium of a signal-augmented game if and only if it is the strategy marginal of a common prior on the state space concentrating on rational states, or equivalently, on states satisfying rationality and common belief in rationality.  This provides another example of how determinacy can be used to reconcile the strategic and epistemic interpretations of game-theoretic solution concepts in greater generality.

Regarding the determinacy assumption in Theorem D from the introduction, we have shown in \cite{Zoble} that the statement $$\mathrm{J(E)} = \mathrm{CB(E)}$$ for every pair of relations $\mathrm{E}$ between strategies and beliefs on Polish spaces is equivalent to the Measurable Uniformization Principle $\mathsf{MUP}$,  which holds in the Solovay model \cite{solovay} and which is a consequence of the Axiom of Determinacy $\mathsf{AD}$ by the results of \cite{measuregame}.

Under $\mathsf{CH}$, an example is given in \cite{Zoble} of a pair of universally measurable relations $\mathrm{E}$ where the equality fails, and in fact it can be arranged that $\mathrm{E} = \mathrm{BR(G)}$ is the best response relation of a game with universally measurable payoffs and best response relations.

Finally, we do not know if $\bPi^1_3$ determinacy is necessary for proving the fundamental theorem $\mathrm{CB(BR(G))} = \mathrm{J(BR(G))}$ for Borel games as in Theorem 32. It is plausible that $\bPi^1_1$ determinacy or even $\bSigma^1_2$ measurability is enough.  The argument of Theorem 9 together with Remark A9 shows that if $\mathrm{J(BR(G))} \in \bSigma^1_2$, and $\bSigma^1_2$ sets are measurable, then the fundamental equivalence holds.

\appendix
\setcounter{thm}{0}
\renewcommand{\thethm}{\thesection\arabic{thm}}
\section{Measures on Projective Sets and Measurable Uniformization}

\begin{lem}[Jankov--von Neumann Uniformization]
Let $X$ and $Y$ be Polish spaces and let $A \subseteq X \times Y$ be analytic. Then there exists a universally measurable function
$$f:\mbox{proj}_X(A) \rightarrow Y$$
such that
$$(x,f(x)) \in A $$
for every $x \in \mbox{proj}_X(A).$  In fact, $f$ can be chosen to be analytically measurable, meaning measurable with respect to the restriction to $\mbox{proj}_X(A)$ of the $\sigma$-algebra generated by the analytic subsets of $X$.
\end{lem}

\begin{lem}[Lubin Measure Extension]
If $X,Y$ are Polish spaces, $A \subseteq X \times Y$ is analytic and $\mu \in \Delta(X)$ with
$$\mu(\mbox{proj}_X(A)) = 1,$$
then there is $\nu \in \Delta(X \times Y)$ with $\nu(A) = 1$ and
$$\mbox{marg}_X(\nu) = \mu.$$
\end{lem}

\begin{proof}
This is proved in \cite{lubin} and stated in this form as Lemma 6 of \cite{arieli}. Put $D = \mbox{proj}_X(A)$. By the Jankov--von Neumann Uniformization Theorem, there is a universally measurable function
$$f:D \rightarrow Y$$
such that $(x,f(x)) \in A$ for every $x \in D$. Since $D$ is universally measurable, we may extend $f$ to a universally measurable function on $X$ by assigning it a fixed value outside $D$.  For Borel $S \subseteq X \times Y$, define
$$\nu(S) = \mu(\{ x \in X \ | \ (x,f(x)) \in S \}).$$
That is, $\nu$ is the Borel probability measure obtained by taking the pushforward
$$\nu = (\mathrm{id}_X,f)_{\ast}\mu.$$
For every Borel $B \subseteq X$ we have
$$\nu(B \times Y) = \mu(B),$$
so $\mbox{marg}_X(\nu) = \mu$.  Moreover, if $S \subseteq A^c$ is Borel, then
$$\{x \in X \ | \ (x,f(x)) \in S\} \subseteq X \setminus D,$$
and hence $\nu(S) = 0$. Since $A$ is universally measurable, it follows that $\nu(A) = 1$. Thus $\nu$ is the desired measure.
\end{proof}

\begin{lem}[Analytic Measure One Lemma]
Suppose $X,Y$ are Polish spaces and $A \subseteq X \times Y$ is $\bSigma^1_1$. Then
$$\{ (x,\mu) \in X \times \Delta(Y) \ | \ \mu(A_x) = 1 \}$$
is $\bSigma^1_1$.
\end{lem}

\begin{proof}  This is a special case of 29.26 of \cite{kechris}.  Anticipating the projective case, we give a direct proof using the measure extension lemma.  We may assume $A = \mbox{proj}_{X \times Y}(C)$ for some closed set
$$C \subseteq X \times Y \times Z,$$
where $Z = \omega^\omega$. The set
$$F = \{ (x,\nu) \in X \times \Delta(Y \times Z) \ | \ \nu(C_x) = 1 \}$$
is closed, as the map
$$(x,\nu) \mapsto \delta_x \otimes \nu$$
is continuous in the weak topology, and
$$\nu(C_x) = (\delta_x \otimes \nu)(C).$$
Since $C$ is closed, the Portmanteau theorem implies that
$$\{ \rho \in \Delta(X \times Y \times Z) \ | \ \rho(C) = 1 \}$$
is closed, and $F$ is its inverse image under this map.  For each $x \in X$ and $\mu \in \Delta(Y)$, the measure extension lemma applied to $C_x \subseteq Y \times Z$ gives
$$\mu(A_x) = 1
\quad \Longleftrightarrow \quad
\exists \nu \in \Delta(Y \times Z) \
\bigl(\nu(C_x) = 1 \ \wedge \ \mbox{marg}_Y(\nu) = \mu\bigr).$$
The reverse implication follows as
$$C_x \subseteq A_x \times Z$$
and $\mu$ is the marginal.  Since the marginal map is continuous, the set
$$H = \{ (x,\mu,\nu) \in X \times \Delta(Y) \times \Delta(Y \times Z)
\ | \ \nu(C_x) = 1 \ \wedge \ \mbox{marg}_Y(\nu) = \mu \}$$
is closed, and therefore
$$\{ (x,\mu) \in X \times \Delta(Y) \ | \ \mu(A_x) = 1 \}
= \mbox{proj}_{X \times \Delta(Y)}(H)$$
is analytic.
\end{proof}

\begin{thm}[Measurable Uniformizations; Moschovakis, Kechris]  Let $n \geq 0$ and assume that $\bPi^1_{2n+1}$-determinacy holds.
Then for any Polish spaces $X,Y$, any $A \subseteq X \times Y$ which is
$\bSigma^1_{2n+2}$ can be uniformized by a universally measurable function.
\end{thm}

\begin{proof}
Fix Polish spaces $X,Y$ and let $A\subseteq X\times Y$ be $\bSigma^1_{2n+2}$.  Assume $n > 0$. Since $\bDelta^1_{2n}\subseteq \bPi^1_{2n+1}$, our hypothesis implies
$\bDelta^1_{2n}$-determinacy.  Hence the pointclasses
$\bPi^1_{2n+1}$ and $\bSigma^1_{2n+2}$ have the uniformization property
(see 6C.5 of \cite{mosch}).
Thus there is a set $U\subseteq A$ with $U\in\bSigma^1_{2n+2}$ such that
$U$ uniformizes $A$.

Define $f:\mbox{proj}_{X}(A)\to Y$ by letting $f(x)$ be the unique $y$ with $(x,y)\in U$,
so that $\mbox{graph}(f)=U$.
For any open set $O\subseteq Y$,
\[
f^{-1}(O)
=\{x\in \mbox{proj}_{X}(A) \ | \  f(x)\in O\}
=\mbox{proj}_X\bigl(U\cap (X\times O)\bigr).
\]
Since $U\cap (X\times O)\in\bSigma^1_{2n+2}$ and $\bSigma^1_{2n+2}$ is closed
under projections (that is closed under $\exists^{\mathbb R}$), it follows that
$f^{-1}(O)\in\bSigma^1_{2n+2}$.

Moreover, $\bPi^1_{2n+1}$-determinacy implies that the pointclass
$\bSigma^1_{2n+2}$ is universally measurable
(see 6G.12 of \cite{mosch}).  Hence $f^{-1}(O)$ is universally measurable for
every open $O\subseteq Y$, and therefore $f$ is an universally measurable
uniformization of $A$. We can extend $f$ to take a constant value outside of $\mbox{proj}_{X}(A)$ so $f$ may be assumed to be total.

For the case $n=0$, the pointclass $\bSigma^1_2$ has the uniformization property by 38.7 of \cite{kechris}.   Under the assumption of Analytic Determinacy (which is equivalent to $\bPi^1_1$-determinacy), $\bSigma^1_2$ sets are universally measurable, and therefore these uniformizations
are universally measurable.
\end{proof}

\begin{lem}[Measure Lifting]
Suppose $X$ and $Y$ are Polish spaces, 
$A\subseteq X\times Y$ is universally measurable, $\mbox{proj}_{X}(A)$ is 
universally measurable, and $A$ admits a universally measurable uniformization. Then for every $\mu\in\Delta(X)$,
\[
\mu(\mbox{proj}_X(A))
=
\max\bigl\{\nu(A)\mid \nu\in\Delta(X\times Y)
\text{ and } \mbox{marg}_{X}(\nu) = \mu\}.
\]
\end{lem}

\begin{proof}  This is an abstraction of Lubin's theorem.  Suppose $\nu\in\Delta(X\times Y)$ and $\mbox{marg}_{X}(\nu) = \mu$.
Then
$$
\nu(A)
\leq \nu(\mbox{proj}_{X}(A)\times Y)
=\mu(\mbox{proj}_X A).$$
Conversely, let $f:X\to Y$ be a universally measurable
uniformization of $A$ and let
$$
\nu=(\mathrm{id}_X,f)_*\mu.$$
Then $\mbox{marg}_{X}(\nu) = \mu$ and
$$
\nu(A)
=\mu\bigl(\{x\in X\mid (x,f(x))\in A\}\bigr)
=\mu(\mbox{proj}_X A).$$
\end{proof}

\begin{rem} In particular, in the setting of the lemma above,

$$\mu(\mbox{proj}_{X}(A)) > 0 \quad\Longleftrightarrow\quad \exists \lambda \in \Delta(X \times Y) \ (\mbox{marg}_{X}(\lambda) = \mu \ \wedge \ \lambda(A) > 0 ),$$
and 
$$\mu(\mbox{proj}_{X}(A)) = 1 \quad\Longleftrightarrow\quad \exists \lambda \in \Delta(X \times Y) \ (\mbox{marg}_{X}(\lambda) = \mu \ \wedge \ \lambda(A) = 1 ).$$
\end{rem}

\begin{rem} Observe that for any universally measurable 
$A\subseteq X\times Y$,
\[
\{(x,\mu)\in X\times\Delta(Y)\mid \mu(A_x)>0\}
=\phi^{-1}(\{ \nu \in \Delta(X \times Y) \ | \ \nu(A) > 0 \}),
\]
and
\[
\{(x,\mu)\in X\times\Delta(Y)\mid \mu(A_x)=1\}
=\phi^{-1}(\{ \nu \in \Delta(X \times Y) \ | \ \nu(A) = 1 \},
\]
where $\phi:X\times\Delta(Y)\to\Delta(X\times Y)$
is the continuous map defined by
\[
\phi(x,\mu)=\delta_x\otimes\mu.
\]
Thus, for any pointclass $\Gamma$ closed under continuous
preimages, if the two sets of measures on the right belong to $\Gamma$, then so do the parameterized versions. \end{rem}

A similar result to the following, assuming full $\mathsf{PD}$, appears as Proposition 9 in  \cite{carassus}.

\begin{lem}[Projective Measure One Lemma]
Let $X,Y$ be Polish spaces and let $\Gamma$ be either $\bSigma^1_n$ or $\bPi^1_n$, where $n \geq 1$.  For $n \geq 2$, assume
$\bPi^1_{n-1}$-determinacy if $n$ is even, and
$\bPi^1_n$-determinacy if $n$ is odd.
If $A \subseteq X \times Y$ with $A \in \Gamma$, then
$$
\{(x,\mu) \in X \times \Delta(Y) \ | \ \mu(A_x) = 1\}
\in \Gamma
$$
and
$$
\{(x,\mu) \in X \times \Delta(Y) \ | \ \mu(A_x) > 0\}
\in \Gamma.
$$
\end{lem}

\begin{proof} We have established the measure-one assertion for
$\bSigma^1_1$ in Lemma A3. The positive-measure version (see also Proposition 7.43 of \cite{shreve}) follows from Lemma A5 and Remark A7.  For the induction we combine Remarks A6 and A7 with Theorem A4.

Note that for any universally measurable $A \subseteq X \times Y$,
$$
\mu(A_x)>0
\quad\Longleftrightarrow\quad
\neg \mu((A^c)_x) =  1,
$$
and
$$
\mu(A_x)=1
\quad\Longleftrightarrow\quad
\neg \mu((A^c)_x) > 0,
$$
where $A^c=(X \times Y)\setminus A$.
Taking complements therefore establishes both assertions for
$\bPi^1_1$. This proves the case $n=1$ without any determinacy
assumption.

In general, the same complementation argument shows that both
assertions for $\bSigma^1_n$ imply both assertions for
$\bPi^1_n$ so to complete an induction (of both assertions for both pointclasses at level $n$) it remains to prove the transfer from
$\bPi^1_n$ to $\bSigma^1_{n+1}$.

Suppose $B \subseteq X \times Y$ is $\bSigma^1_{n+1}$.
Let $Z=\omega^\omega$ and choose
$A \subseteq X \times Y \times Z$ in $\bPi^1_n$ such that
$$
B=\operatorname{proj}_{X \times Y}(A).
$$
We have 
$$
\mu(B_x)>0
\quad\Longleftrightarrow\quad
\exists \nu \in \Delta(Y \times Z)
\bigl(\operatorname{marg}_Y(\nu)=\mu
\ \wedge\ \nu(A_x)>0\bigr),
$$
and
$$
\mu(B_x)=1
\quad\Longleftrightarrow\quad
\exists \nu \in \Delta(Y \times Z)
\bigl(\operatorname{marg}_Y(\nu)=\mu
\ \wedge\ \nu(A_x)=1\bigr),
$$
combining Theorem A4 and Lemma A5 under our determinacy assumption for level $n+1$.  By the induction hypothesis, the sets
$$
\{(x,\nu) \in X \times \Delta(Y \times Z)
\ | \ \nu(A_x)>0\}
$$
and
$$
\{(x,\nu) \in X \times \Delta(Y \times Z)
\ | \ \nu(A_x)=1\}
$$
are $\bPi^1_n$. Since the marginal map is continuous, the
condition $\operatorname{marg}_Y(\nu)=\mu$ is closed.
The two equivalences therefore express the
corresponding sets for $B$ as projections of
$\bPi^1_n$ sets. Hence both are $\bSigma^1_{n+1}$.
\end{proof}

\begin{rem}  In particular, $\bPi^1_3$-determinacy suffices for 
$\bSigma^1_3$, and $\bPi^1_1$-determinacy suffices for $\bSigma^1_2$.  Note that as an immediate consequence, if the hypotheses apply and  $A \subseteq X$ is in $\Gamma$, then $\{\mu \in \Delta(X) \ | \ \mu(A) = 1\}$ is also in $\Gamma$.  \end{rem}

\begin{rem}  The argument proves the projective extension of Lubin's theorem.  Suppose $\mathsf{PD}$ holds, $X,Y$ are Polish, $A \subseteq X \times Y$ is projective, $\mu \in \Delta(X)$, and $\mu(\mbox{proj}_{X}(A)) = 1$.  Then there is $\nu \in \Delta(X \times Y)$ such that $\nu(A) = 1$ and $\mbox{marg}_{X}(\nu) = \mu$.  \end{rem}

\begin{lem}[Normed Induction Theorem; Moschovakis]
Assume $\bDelta^1_{2n}$-Determinacy for some $n \geq 1$.  Let $X$ be a Polish space and suppose
$$\Psi:\mathcal{P}(X) \rightarrow \mathcal{P}(X)$$
is a monotone expansion operator which is
$\bPi^1_{2n+1}$-on-$\bPi^1_{2n+1}$, that is, for every
Polish space $Y$ and every $A \in \bPi^1_{2n+1}(Y \times X)$,
$$\{(y,x) \in Y \times X \mid x \in \Psi(A_y)\}
\in \bPi^1_{2n+1}.$$
Then
$$\Psi^\infty(\emptyset) \in \bPi^1_{2n+1}.$$
The same conclusion holds for $n=0$ in $\mathsf{ZFC}$.
\end{lem}

\begin{proof}  By monotone and expansive we mean 
$$A \subseteq B \Longrightarrow \Psi(A) \subseteq \Psi(B,)$$ and 
$$A \subseteq \Psi(A)$$
respectively, for $A,B \in \mathcal{P}(X)$.  The set 
$\Psi^\infty(\emptyset)$ is obtained by transifinite iteration of $\Psi$ and is the least fixed point of $\Psi$.

By the First Periodicity Theorem of Martin and Moschovakis
\cite[Theorem~39.1]{kechris}, the $\bDelta^1_{2n}$-determinacy hypothesis implies that the pointclass $\bPi^1_{2n+1}$ is ranked for $n > 0$. The result now follows
from the Normed Induction Theorem of Moschovakis
\cite[Theorem~10.2]{moschovakis2010} as formulated in \cite[Exercise~35.29]{kechris}, which also gives the case $n=0$ as $\bPi^1_{1}$ is a ranked class in $\mathsf{ZFC}$.  \end{proof}

\begin{rem}  The Normed Induction Theorem holds more generally for ranked classes satisfying certain closure properties and uses the Kleene Fixed Point Theorem below, which also holds more generally.  We have integrated this proof into the proof of Theorem 9.  \end{rem}

\begin{lem}[Kleene Fixed Point Lemma]
Let $\Gamma$ be a projective pointclass, that is, 
$\Gamma = \bPi^1_n$ or $\Gamma = \bSigma^1_n$ for some $n > 0$.
For each Polish space $X$, there is a $2^\omega$-universal set
$$U \subseteq 2^\omega \times X$$ for $\Gamma(X)$ with the
property that for every $P \in \Gamma(2^\omega \times X)$,
there is $p \in 2^\omega$ with
$$U_p = P_p.$$
\end{lem}

\begin{proof}
We follow 35.26 of Kechris \cite{kechris}. Recall that $U \subseteq 2^\omega \times X$ is $2^\omega$-universal
for $\Gamma(X)$ (see 22.2 of \cite{kechris}) if
$U \in \Gamma(2^\omega \times X)$ and
$$\{U_p \ | \ p \in 2^\omega\} = \Gamma(X).$$
There is such a set (see 37.7 of \cite{kechris}) for any
Polish space $X$. Let $V$ be $2^\omega$-universal for
$\Gamma(2^\omega \times X)$, so
$$V \subseteq 2^\omega \times (2^\omega \times X).$$
For $p \in 2^\omega$, define $(p)_0,(p)_1 \in 2^\omega$ by
$$(p)_0(n)=p(2n)
\qquad\text{and}\qquad
(p)_1(n)=p(2n+1),$$
and write
$$p=(p)_0 \ast (p)_1.$$
Thus $\ast$ interleaves two elements of $2^\omega$.

We now define
$$U(p,x) \Longleftrightarrow V((p)_0,(p)_1,x).$$
Since the map $(p,x)\mapsto((p)_0,(p)_1,x)$ is continuous,
$U \in \Gamma(2^\omega \times X)$. Moreover, given
$A \in \Gamma(X)$, choose $q \in 2^\omega$ with
$V_q=2^\omega \times A$. Then $U_{q \ast r}=A$ for every
$r \in 2^\omega$, so $U$ is $2^\omega$-universal for
$\Gamma(X)$.

Given $P \in \Gamma(2^\omega \times X)$, the set
$$Q=\{(p,x) \in 2^\omega \times X \ | \ P(p \ast p,x)\}$$
belongs to $\Gamma(2^\omega \times X)$, since
$(p,x)\mapsto(p \ast p,x)$ is continuous. By universality
of $V$, there is $q_0 \in 2^\omega$ with
$$V(q_0,p,x) \Longleftrightarrow P(p \ast p,x).$$
Let $p_0=q_0 \ast q_0$. Then
$$
U(p_0,x)
\Longleftrightarrow V(q_0,q_0,x)
\Longleftrightarrow P(q_0 \ast q_0,x)
\Longleftrightarrow P(p_0,x).
$$
Thus $U_{p_0}=P_{p_0}$, as required.
\end{proof}

\section{The Universal Type Space}
\setcounter{thm}{0}
\renewcommand{\thethm}{\thesection\arabic{thm}}
We present the construction of the universal type structure from \cite{brand} via the Kolmogorov Extension Theorem, and localize the notion of common belief in coherency (which we call hereditary coherency).  For the following see for example Corollary 15.27 of \cite{ali}. This countable product version of the Kolmogorov Extension Theorem for Polish spaces is available in $\mathsf{ZF}+\mathsf{DC}$, that is it does not require the full Axiom of Choice.

\begin{thm}[Kolmogorov Extension Theorem]
Let $(Z_n)_{n\in\mathbb{N}}$ be a sequence of Polish spaces.  For each
$n \in \mathbb{N}$, let $\mu_n$ be a Borel probability measure on
\[
\prod_{k=1}^n Z_k .
\]
Assume that the family $(\mu_n)_{n\in\mathbb{N}}$ is consistent, in the sense
that for every $n \in \mathbb{N}$,
\[
(\pi_n)_\ast \mu_{n+1} = \mu_n,
\]
where
\[
\pi_n : \prod_{k=1}^{n+1} Z_k \to \prod_{k=1}^n Z_k
\]
is the canonical projection onto the first $n$ coordinates.  Then there exists a unique Borel probability measure $\mu$ on
\[
Z = \prod_{n=1}^\infty Z_n
\]
such that for every $n \in \mathbb{N}$,
\[
(\rho_n)_\ast \mu = \mu_n,
\]
where
\[
\rho_n : \prod_{k=1}^\infty Z_k \to \prod_{k=1}^n Z_k
\]
is the canonical projection onto the first $n$ coordinates.
\end{thm}

\subsection{Construction of the Type Spaces}

Starting with Polish spaces $X_1,X_2$ we construct the Polish spaces $T_i$ and homeomorphisms $$\lambda_i : T_i \rightarrow \Delta(X_j \times T_j)$$ used in the definition of common belief.
The spaces $T_i$ and maps $\lambda_i$ are called the universal type structure in the literature. A type is a hereditarily coherent sequence of measures. Throughout, $i,j \in \{1,2\}$ with $i \neq j$, the strategy spaces $X_i$ are nonempty Polish spaces, and spaces of probability measures carry the topology of weak convergence.

\begin{defn} Adapting \cite{brand}, for each $i$ set $X^0_i = X_j$ and for $n>0$ define
$$X^n_i = X^{n-1}_i \times \Delta(X_j^{n-1}).$$
Thus
$$X^n_i = X_j \times \Delta(X_j^0) \times \Delta(X_j^1) \times ... \times \Delta(X_j^{n-1}).$$
We think of $X_i^n$ as the $n^{th}$-order space of uncertainty for player $i$, and $\Delta(X_i^n)$ represents the space of $(n+1)^{st}$-order beliefs for player $i$. Thus $\delta \in \Delta(X_i^n)$ is a measure for player $i$ over the strategies for player $j$ and the beliefs of player $j$ at every level up to and including level $n$.\end{defn} 

Each $X_i^n$ is Polish by induction. For each $i$, let
$$T^0_i = \prod_{n>0} \Delta(X^{n-1}_i),$$
\noindent which is Polish in the product topology. $T_i \subseteq T_i^0$ will be a certain closed subspace.  Let $T^{1}_i$ consist of all sequences
$$\delta_i = (\delta_i^1,\delta_i^2,...) \in T^0_i,$$
\noindent that is, each $\delta_i^n \in \Delta(X_i^{n-1})$ for $n>0$, which are coherent in the sense that
$$\mbox{marg}_{X^{n-2}_i}(\delta^n_i) = \delta^{n-1}_i$$
for every $n>1$. Marginalization is continuous, so $T^{1}_i$ is a closed subspace of $T^{0}_i$ and hence Polish. The space $X_j \times T_j^0$ is the countable product whose finite initial products are the spaces $X_i^n$. For each $\delta_i \in T^{1}_i$ there is a unique $\delta^{*}_i \in \Delta(X_j \times T^0_j)$ with
$$\delta^{n+1}_i = \mbox{marg}_{X_i^n} \delta^{*}_i$$
for every $n \geq 0$, by the Kolmogorov Extension Theorem. This defines a homeomorphism
$$\lambda_i : T^{1}_i \rightarrow \Delta(X_j \times T_j^{0})$$
\noindent given by $\lambda_i(\delta_i) = \delta^{*}_i$ (see Proposition 1 of \cite{brand}). 

\begin{lem} The maps $\lambda_i : T^{1}_i \rightarrow \Delta(X_j \times T_j^{0})$ given by $\lambda_i(\delta_i) = \delta^{*}_i$ are homeomorphisms.  \end{lem}
\begin{proof}
The map $\lambda_i$ is bijective as every measure on
$X_j\times T_j^0$ determines a coherent sequence of marginals on the spaces $X_i^n$, and these marginals uniquely determine the measure.  That $\lambda_i$ is a homeomorphism uses the fact that convergence of
the finite initial marginals implies weak convergence on
$X_j \times T_j^0$. To see this, suppose
$(\delta_{i,m})$ converges to $\delta_i$ in $T_i^1$, and write
$\mu_m = \lambda_i(\delta_{i,m})$ and
$\mu = \lambda_i(\delta_i)$. The marginals of $\mu_m$ on $X_j$
and on each coordinate $\Delta(X_j^{n-1})$, $n>0$, converge
weakly to the corresponding marginals of $\mu$, and hence
are uniformly tight. Given $\varepsilon>0$, choose compact
sets $K_0 \subseteq X_j$ and
$K_n \subseteq \Delta(X_j^{n-1})$, $n>0$, such that
$$
\sup_m \mu_m\bigl((X_j \setminus K_0)\times T_j^0\bigr)
< \frac{\varepsilon}{2}
$$
and
$$
\sup_m \mu_m\bigl(\{(x_j,\delta_j)\in X_j\times T_j^0 \ | \ 
\delta_j^n\notin K_n\}\bigr)
< \frac{\varepsilon}{2^{n+1}}
$$
for each $n>0$.  Then $K=K_0\times\prod_{n>0}K_n$ is compact and
$$
\sup_m \mu_m(K^c)
\leq \frac{\varepsilon}{2}
+\sum_{n>0}\frac{\varepsilon}{2^{n+1}}
=\varepsilon.
$$
Thus $(\mu_m)$ is uniformly tight. By Prokhorov's theorem,
every subsequence has a weakly convergent further subsequence.
Any such limit has the same finite initial marginals as $\mu$
and hence equals $\mu$. Consequently $\mu_m\to\mu$ weakly,
so $\lambda_i$ is continuous. Its inverse is continuous
because marginalization is continuous.
\end{proof}

\begin{defn}[The type spaces $T_i$] For $k>1$ and for each $i$ define
$$T^{k}_i = \{ \delta_i \in T^{1}_{i} \ | \ \delta_i^{*}(X_j \times T_j^{k-1})=1 \},$$
and let
$$T_i = \bigcap_{k\geq 1} T_i^k.$$
\end{defn}

\begin{lem} The restrictions $\lambda_i : T_i \rightarrow \Delta(X_j \times T_j)$ are homeomorphisms.
\end{lem}
\begin{proof} See Proposition 2 of \cite{brand}. 
The sets $T_i^k$ are decreasing and closed. This follows by induction, since the measures assigning probability one to a closed set form a closed set in the topology of weak convergence. Thus $T_i$ is closed and hence Polish. For $\delta_i \in T_i$ we have
$$\delta_i^{*}(X_j \times T_j)=1.$$
Conversely, if a measure in $\Delta(X_j \times T_j^0)$ assigns probability one to $X_j \times T_j$, its inverse image under $\lambda_i$ belongs to every $T_i^k$. Identifying $\Delta(X_j \times T_j)$ with the naturally
homeomorphic subspace of measures in
$\Delta(X_j \times T_j^0)$ concentrated on $X_j \times T_j$, it follows that the restriction
$$\lambda_i : T_i \rightarrow \Delta(X_j \times T_j)$$
\noindent is a homeomorphism  \end{proof}

\begin{defn} The elements of $T_i$ are called types for player $i$ and are said to satisfy common certainty of coherency.  We call the structure $$((T_i,\lambda_i) \ | \ i \in \{1,2\})$$ the universal type structure.  \end{defn}

\begin{rem}[Cylinder Sets]\label{rem:type-cylinder-sets} Suppose $\delta_i \in T_i$ is a type. Suppose $B$ is a Borel subset of
$$X_i^n = X_j \times \Delta(X_j^0) \times \Delta(X_j^1) \times ... \times \Delta(X_j^{n-1}).$$
Then
$$\lambda_i(\delta_i)( \{ (t,\delta_j) \in X_j \times T_j \ | \ (t,\delta_j^1,...,\delta_j^n) \in B \} ) = \delta_i^{n+1}(B).$$
For $n=0$, this is the corresponding identity for the strategy marginal. This is by definition of the Kolmogorov Extension in our setting. The measure $\lambda_i(\delta_i)$ is uniquely determined by its values on the cylinder sets. The same identity holds for $\delta_i \in T_i^1$, with $T_j^0$ in place of $T_j$.
\end{rem}

\subsection{Localizing Common Certainty of Coherence}

\begin{defn}[Hereditary Coherence]\label{def:hereditary-coherence}  We say a measure, specifically an $n^{th}$-order belief, is hereditarily coherent if it concentrates on coherent sequences of hereditarily coherent measures. Similarly, we say a type is hereditarily coherent if it is a coherent sequence of hereditarily coherent measures. More precisely, we say $(s,\delta_j^1,...,\delta_j^n) \in X_i^n$ is coherent if
$$\mbox{marg}_{X^{k-2}_j}(\delta^k_j) = \delta^{k-1}_j$$
for $k=2,...,n$. We say $\delta_i^{n+1} \in \Delta(X_i^n)$ concentrates on coherent sequences if the set of coherent sequences $(s,\delta_j^1,...,\delta_j^n) \in X_i^n$ is assigned measure one by $\delta_i^{n+1}$.

Every first and second order belief is declared hereditarily coherent. We inductively define $\delta^{n+1}_i$ to be hereditarily coherent, for $n \geq 2$, as follows.  For $n=2$ we require only that $\delta^{n+1}_i$ concentrate on coherent sequences. For $n>2$ we require that it concentrate on coherent sequences of hereditarily coherent measures. A finite sequence $(\delta_i^1,...,\delta_i^n)$, or a tuple $(s,\delta_i^1,...,\delta_i^n)$ with an additional strategy coordinate, is hereditarily coherent if its belief coordinates are coherent and each is a hereditarily coherent measure.

We let $H_i^n$ be the set of hereditarily coherent sequences $(\delta_i^1,...,\delta_i^n)$, and let $H_i^0$ consist of the empty sequence. These sets are closed. Indeed, coherence is a closed condition, and, inductively, a belief of order $n+1$ is hereditarily coherent precisely when it assigns probability one to the closed subset $X_j \times H_j^n$ of $X_i^n$. This also applies for $n=0,1$, when this subset is all of $X_i^n$. 
\end{defn}

\begin{lem}[Local Version of Common Certainty of Coherency]\label{lem:local-common-certainty}  Suppose
$$\delta_i = (\delta_i^1,\delta_i^2,...) \in T_i^1$$
is a coherent sequence of measures. Then $\delta_i \in T_i$, that is, $\delta_i$ satisfies common certainty of coherency, if and only if each $\delta_i^n$ is a hereditarily coherent measure.  That is,$$\forall \delta_i \in T_i^1 \ \left(\ \delta_i \in T_i \Longleftrightarrow \forall n \ (\delta_i^1,...,\delta_i^n) \in H_i^n \ \right)$$
\end{lem}

\begin{proof}
For $m\geq 1$, let $p_m$ be the projection that drops the opponent's
$m$th-order belief:
\[
  p_m(x_j,\delta_j^1,\ldots,\delta_j^m)
  =(x_j,\delta_j^1,\ldots,\delta_j^{m-1}),
\]
where $p_1(x_j,\delta_j^1)=x_j$.  Let $C_{i,0}^n$ be the set of all coherent sequences
$(\delta_i^1,\ldots,\delta_i^n)$.  In particular, $C_{i,0}^1$ consists of all first-order beliefs.
Recursively, let $C_{i,k+1}^n$ consist of those
$(\delta_i^1,\ldots,\delta_i^n)\in C_{i,k}^n$ satisfying
\[
  \delta_i^{m+1}(X_j\times C_{j,k}^m)=1
  \qquad\text{for every }1\leq m<n.
\]
The sets $C_{i,k}^n$ are closed by induction, with $k=0$ following by continuity of the marginal maps.
We first show that for every $k\geq 0$ and every $\delta_i\in T_i^1$,
\begin{equation}
  \delta_i\in T_i^{k+1}
  \quad\Longleftrightarrow\quad
  (\delta_i^1,\ldots,\delta_i^n)\in C_{i,k}^n
  \quad\text{for every }n\geq 1.
  \tag{*}
\end{equation}
For $k=0$ this is the definition of coherence. Suppose $(*)$ holds
for $k$. Applied to player $j$, this expresses $X_j\times T_j^{k+1}$
as the intersection of the cylinders determined by
$X_j\times C_{j,k}^n$ for $n\geq 1$. By
Remark~\ref{rem:type-cylinder-sets}, we have
\begin{align*}
  \delta_i\in T_i^{k+2}
  &\iff \delta_i^*(X_j\times T_j^{k+1})=1 \\
  &\iff \delta_i^{n+1}(X_j\times C_{j,k}^n)=1
         \quad\text{for every }n\geq 1 \\
  &\iff (\delta_i^1,\ldots,\delta_i^n)\in C_{i,k+1}^n
         \quad\text{for every }n\geq 1,
\end{align*}
which gives $(*)$.  We now finish the proof by showing by induction on $n$ that
\begin{equation}
     H_i^n=\bigcap_{k\geq 0}C_{i,k}^n.
\tag{**}
\end{equation}
For $n=1$ both sides consist of all first-order beliefs. Suppose (**) holds through order $n$, and let
$(\delta_i^1,\ldots,\delta_i^{n+1})\in C_{i,0}^{n+1}$. Then
\begin{align*}
  (\delta_i^1,\ldots,\delta_i^{n+1})
    \in\bigcap_{k\geq 0}C_{i,k}^{n+1}
  &\iff \delta_i^{m+1}(X_j\times C_{j,k}^m)=1
       \quad\text{for all }1\leq m\leq n,\ k\geq 0 \\
  &\iff \delta_i^{m+1}(X_j\times H_j^m)=1
       \quad\text{for all }1\leq m\leq n \\
  &\iff (\delta_i^1,\ldots,\delta_i^{n+1})\in H_i^{n+1}.
\end{align*}
The second equivalence uses the induction hypothesis and closure of measure one sets under countable intersections, and the last equivalence is by
definition of hereditary coherence.  Since $T_i=\bigcap_{k\geq 0}T_i^{k+1}$, intersecting $(*)$ over $k$ gives the result. \end{proof}

\begin{rem} By Lemma B9,
$$T_i = \{ \delta_i \in T_i^0 \ | \
(\delta_i^1,...,\delta_i^n) \in H_i^n
\mbox{ for every } n>0 \}.$$
If $p_i^n$ denotes the projection of $T_i^0$ onto its first
$n$ belief coordinates, this can be written as
$$T_i = \bigcap_{n>0} (p_i^n)^{-1}(H_i^n).$$
Thus $T_i$ is the inverse limit of the spaces $H_i^n$
under the natural truncation maps. In particular, closedness
of the sets $H_i^n$ gives another proof that $T_i$ is closed.\end{rem}

\begin{rem} Note that if $(s,\delta_i^1,...,\delta_i^{n-1})$ is hereditarily coherent, and $\delta_i^n \in \Delta(X_i^{n-1})$ concentrates on coherent sequences of hereditarily coherent measures and coheres in that
$$\mbox{marg}_{X_i^{n-2}}(\delta_i^n) = \delta_i^{n-1},$$
then $(s,\delta_i^1,...,\delta_i^n)$ is hereditarily coherent. Here $n\geq 2$.  In practice, this is what needs to be checked in inductive constructions of types. \end{rem}

\end{document}